\documentclass[reqno,10pt]{article}

\usepackage[english]{babel}
\usepackage[utf8]{inputenc}
\usepackage{fec}
\usepackage[a4paper, total={6.5in, 8.6in}]{geometry}
\usepackage[algo2e]{algorithm2e}

\usepackage{xcolor}
\usepackage{comment}
\usepackage{mathtools}
\usepackage{amsmath}
\usepackage{graphicx}
\usepackage{booktabs}
\usepackage[colorinlistoftodos]{todonotes}
\newtheorem{theorem}{Theorem}
\newtheorem{definition}{Definition}
\newtheorem{lemma}{Lemma}
\newtheorem{corollary}{Corollary}
\newtheorem{proposition}{Proposition}

\newtheorem{remark}{Remark}
\newenvironment{keywords}
{\par\noindent\textbf{Keywords:}\ }
{\par}
\newenvironment{AMS}
{\par\noindent\textbf{2020 Mathematics Subject Classification:}\ }
{\par}

\newcommand{\bra}[1]{\left\langle{#1}\right|}
\newcommand{\ket}[1]{\left|{#1}\right\rangle}

\newcommand{\wtx}{\ensuremath{\widetilde{x}}}
\newcommand{\wts}{\ensuremath{\widetilde{s}}}
\newcommand{\wtw}{\ensuremath{\widetilde{w}}}
\newcommand{\wtT}{\ensuremath{\widetilde{T}}}
\newcommand{\wtR}{\ensuremath{\widetilde{R}}}
\newcommand{\wtr}{\ensuremath{\widetilde{r}}}
\newcommand{\wtDx}{\ensuremath{\widetilde{\Delta x}}}
\newcommand{\wtDs}{\ensuremath{\widetilde{\Delta s}}}
\newcommand{\wty}{\ensuremath{\widetilde{y}}}
\newcommand{\wtDy}{\ensuremath{\widetilde{\Delta y}}}

\newcommand{\mat}{\ensuremath{\textbf{mat}}}

\renewcommand{\diag}{\ensuremath{\textbf{diag}}}

\newcommand{\overbar}[1]{\mkern 1.5mu\overline{\mkern-1.5mu#1\mkern-1.5mu}\mkern 1.5mu}

\usetikzlibrary{quantikz2}

\title{Quantum Interior Point Methods for Second-Order Cone Optimization Problems}
\author{Brandon Augustino\thanks{Department of Industrial and Systems Engineering, Lehigh University, Bethlehem, PA, USA}
\and Adrian Harkness\footnotemark[1]
\and Mohammadhossein Mohammadisiahroudi\thanks{Department of Mathematics and
Statistics, Quantum Science Institute, University of Maryland, Baltimore County,
Baltimore, MD, USA}
\and Giacomo Nannicini\thanks{Department of Industrial and Systems Engineering,
and Department of Electrical and Computer Engineering, University of Southern
California, Los Angeles, CA, USA}
\and Tam\'as Terlaky\footnotemark[1] \thanks{Corresponding author. Email: \texttt{terlaky@lehigh.edu}}
\and Luis Zuluaga\footnotemark[1]}
\date{\today}

\begin{document}

\maketitle
\begin{abstract}
    We present an inexact-feasible quantum interior point method for second-order conic optimization problems. Our analysis establishes the polynomial convergence for a short-step primal-dual algorithm based on the Monteiro-Zhang (MZ) family of directions. These results combine recent progress in quantum linear system solvers and the block-encoding technique with a classical optimization tool known as iterative refinement. In the presence of quantum-accessible storage (also known as QRAM), we are able to obtain speedups in terms of the size of the problem, at the price of a quadratic dependence on an upper bound for the condition number of the constraint matrix $A$.
\end{abstract}

\begin{center}
    \textit{This paper is dedicated to Professor Masakazu Kojima
    on the occasion of his 80th birthday.}
\end{center}

\begin{keywords}
   Quantum Computing, Interior Point Methods, Second-Order Cone Optimization, Quantum Linear System Algorithms, Iterative Refinement.
\end{keywords}

\begin{AMS}
  68Q25, 68R10, 68U05
\end{AMS}

\section{Introduction}
In Second-Order Cone Optimization (SOCO) \cite{andersen2003implementing, boyd2004convex, nesterov1994interior}, one seeks to minimize a linear objective function subject to a feasible region defined by the intersection of an affine space with the Cartesian product of a finite number of second-order cones.  Interchangeably referred to as the quadratic, \textit{Lorentz} or ``ice-cream" cone, a second-order cone can be defined as
\begin{equation*}
    \Kcal = \left\{ (x_1, x_2, \dots, x_n) \in \R{n} : x_1^2 - \sum_{i=2}^n x_i^2 \geq 0, x_1 \geq 0 \right\}. 
\end{equation*}
Second-order cones admit a matrix representation; for any $x \in \R{n}$, consider the matrix 
\begin{equation}
    \text{Arw}(x) = \begin{pmatrix}
    x_1 & x_{2:n} \\
    x^{\top}_{2:n} & x_1 I_{n-1}
    \end{pmatrix},
\end{equation}
where $x_{2:n} \equiv (x_2, x_3, \dots, x_n)$ and $I_{n-1}$ denotes the identity matrix of order $n-1$. One can easily verify that $x \in \Kcal ~\text{if and only if}~\text{Arw}(x)~\text{is positive semidefinite}$. Accordingly, SOCO can be cast as a special case of Semidefinite Optimization (SDO) \cite{sam2024on}. Linear Optimization (LO) is a special case of SOCO. 

Given the relationship to LO and SDO, it should come as no surprise that there are polynomial-time algorithms for SOCO \cite{andersen2003implementing, nesterov1994interior}. Polynomial time algorithms for LO date back to the ellipsoid method \cite{khachiyan1980polynomial}. Later, Karmarkar introduced his interior point method (IPM) for LO problems that exhibited a favorable running time compared to the ellipsoid method \cite{karmarkar1984new}. Nesterov and Nemirovskii \cite{nesterov1988general} presented the first polynomial time IPM for general optimization problems over homogenous and self-dual (or, \textit{symmetric)} cones, introducing the paradigm of self-concordant barrier functions. As discussed in \cite{nesterov1994interior}, one approach to solving SOCO problems (SOCOPs) is to recast SOCO as a special class of SDO and apply an IPM to the resulting SDO reformulation. However, IPMs for SOCO allow an iteration bound that depends on the number of cones $n$, whereas the iteration bound for the SDO approach depends on the number of variables. In SOCO, the number of variables may be much larger than the number of second-order cones, implying that the direct approach is preferred \cite{nesterov1994interior}. 

Significant efforts were thus made to adapt the search direction results of SDO to SOCO. An important step in this area of research was made by Alder and Alizadeh \cite{adler1995primal}, who developed the SOCO analog of the Alizadeh-Haeberly-Overton (AHO) search direction for SDO \cite{alizadeh1998primal}. Likewise, Faybusovich provided analysis for the Nesterov-Todd method for SOCO \cite{faybusovich1997linear}. Both Monteiro \cite{monteiro2000polynomial} and Tsuchiya \cite{tsuchiya1997polynomial} analyzed various search directions for SOCO using Jordan algebraic techniques. In our work, we choose the Nesterov-Todd (NT) \cite{nesterov1997self, todd1998nesterov} direction, though our analysis generalizes for any member of the Monteiro-Zhang family of search directions for SOCO. 

SOCO has historically received a considerable amount of attention, as many optimization problems can be expressed as SOCOPs (see e.g., \cite{jarre1998optimal, lobo1998applications, xue1997efficient}). Notable applications include quadratically constrained convex quadratic optimization, robust linear optimization, portfolio optimization problems such as those presented by Markowitz \cite{boyd2004convex, markowitz1959portfolio}, and the support vector machine training problem (SVM) \cite{cortes1995support}. In fact, portfolio optimization and SVM have each been proposed as applications for quantum computing \cite{kerenidis2019port, rebentrost2018quantum, rebentrost2014quantum}, however, efforts to develop a convergent quantum algorithm for directly solving SOCOPs have been unsuccessful.

\subsection{Literature Review}
The first quantum algorithm for SOCO was the Quantum Interior Point Method (QIPM) presented by Kerenidis and Prakash in  \cite{kerenidis2019quantum}. At a high level, their idea is to use a quantum linear system algorithm (QLSA) to obtain a speed up for the bottleneck of the classical IPM; solving the Newton linear system. Specifically, in each iteration the Newton system coefficient matrix is block-encoded using quantum random access memory (QRAM) and subsequently solved with a QLSA developed by \cite{chakraborty2018power}, which can be accomplished in time polylogarithmic in the dimension of the problem (though this excludes the time to extract a classical estimate of the solution). The claim in \cite{kerenidis2019quantum} is that an $\epsilon$-approximate solution to an SOCOP can be found with their algorithm in time  
$$ \Ocal \left( \sqrt{n} K \frac{\kappa \theta}{\delta} \cdot \operatorname{polylog} \left( K, \kappa, \frac{1}{\epsilon} \right)   \right)$$
 where $\epsilon$ is the optimality gap, $n$ is the number of second-order cones, $K$ the total number of variables, $\kappa$ is a universal upper bound for the condition number of the Newton systems, $\theta \leq \sqrt{K}$ is a factor coming from quantum linear system solvers and $\delta$ is the error parameter for the tomography algorithm. 
 
 Now, to obtain a $\xi$-precise estimate (in $\ell_2$-norm accuracy) of the solution to the Newton linear systems using the tomography algorithm in \cite{kerenidis2019quantum}, one needs to set $\delta = \xi^2/\kappa^2$, meaning the running time is more accurately written as
 $$\Ocal\left( \sqrt{n} K \frac{\kappa^3 \theta}{\xi^2} \cdot \operatorname{polylog} \left( K, \kappa, \frac{1}{\epsilon} \right)\right).$$ 
 Further, to obtain a solution with optimality gap less than $\epsilon$, the precision of the tomography step will need to satisfy $\xi \leq \epsilon$. Consequently, the complexity bound simplifies to 
  $$\tilde{\Ocal} \left( \sqrt{n} K \frac{\kappa^3 \theta}{\epsilon^2}  \cdot \operatorname{polylog} \left( K, \kappa, \frac{1}{\epsilon} \right) \right).$$ 
 However, the algorithm presented in \cite{kerenidis2019quantum} is not convergent for SOCOPs due to reasons that we discuss below. Consequently, even with the noted clarifications, the above running time does not settle the complexity of QIPMs for SOCO. 
 
Similar to other early QIPMs (see e.g., \cite{casares2020quantum, kerenidis2020quantum}), the QIPM in \cite{kerenidis2019quantum} attempts to directly quantize a classical IPM (in this case, the IPM of \cite{monteiro2000polynomial}). This leads to two critical issues, which in turn prevent establishing proper convergence when applied to SOCOPs. The first major issue is the way in which the tomography errors are handled. In their analysis, the authors in \cite{kerenidis2019quantum} consider a feasible neighborhood of the central path, which requires that the primal and dual solutions remain in the interior of the primal and dual feasible sets until the algorithm terminates. This in turn only occurs when primal and dual feasibility are satisfied \textit{exactly}, which in general is not guaranteed using a quantum computer unless one modifies the Newton linear system using an orthogonal subspace (or nullspace) representation \cite{augustino2021quantum}. We discuss this issue from a technical standpoint in Section \ref{ss:Nullspace}, but we can summarize it as follows: the QIPM of \cite{kerenidis2019quantum} is in actuality an \textit{infeasible} QIPM, but uses the analysis of a feasible IPM. One could prove convergence for their method by amending the issues of symmetrization, and conducting a new analysis which considers an \textit{infeasible} central path and its neighborhood. We point out however, that infeasible QIPMs exhibit a number of disadvantages when compared to their feasible counterpart (see e.g., \cite{augustino2021quantum}); their iteration complexity of $\Ocal(n^2 \log(1/\epsilon))$ is worse with respect to $n$, and other aspects of the framework lead to a far less efficient algorithm compared to the QIPM we present here. The next major issue is that they neglect the issue of symmetrizing the Newton linear system to obtain the Monteiro-Zhang search directions for SOCO and convergence results for the neighborhood they consider are only guaranteed when using these search directions. In particular, the authors in \cite{kerenidis2019quantum} consider the AHO direction, which is known to be well defined only in the $\Ncal_{\infty}(\gamma)$ neighborhood of the central path with $\gamma \in (0,\frac{1}{3})$ (see, e.g., \cite{monteiro2000polynomial}), and it is not the neighborhood used in the analysis of  \cite{kerenidis2019quantum}.  

QIPMs with a complete convergence proof were developed by Augustino et al. \cite{augustino2021quantum} for SDO. To overcome the challenges overlooked by previous methods, they present two different algorithms. The first method quantizes the classical Inexact-Infeasible Interior Point Method (II-IPM) from Zhou and Toh \cite{zhou2004polynomiality}, but the complexity of the resulting II-QIPM is found to be worse in every parameter when compared to classical IPMs. The second is a novel algorithm, which they call an Inexact-Feasible QIPM (IF-QIPM). By defining the primal and dual search directions as a linear combinations of bases for the nullspaces and rowspaces of the constraint matrices, they demonstrate one way to guarantee feasibility of the iterates regardless of errors from tomography. The time complexity of their IF-QIPM is 
$$   \tilde{\Ocal}\left( \frac{n^{4} \kappa^2}{\epsilon}
 \right),$$
achieving a quantum speedup in the dimension over classical IPMs for SDO when $m = \Ocal(n^2)$, at the cost of quadratic dependence on the upper bound of condition number of the Newton linear system constraint matrix, $\kappa$. The inexact-feasible QIPM framework was further
extended by Wu et al. \cite{Wu2023QuadraticQIPM}
to linearly constrained quadratic optimization.
A similar orthogonal subspaces system (OSS) formulation was
developed for SOCO by Augustino et al.
\cite{Augustino2021SOCO} in a technical report posted online in 2021. This formulation preserves primal and dual
feasibility despite the errors introduced by quantum
linear system solvers and quantum state tomography.

Subsequently, Dalzell et al.
\cite{Dalzell2023EndToEnd,Dalzell2024Patent}
investigated QIPMs for SOCO and provided an end-to-end
quantum resource analysis, including explicit quantum
circuit constructions, preconditioning techniques, and
numerical experiments for portfolio optimization.
Their work considers three formulations: an
inexact-infeasible QIPM (II-QIPM), an inexact-feasible
QIPM (IF-QIPM), and an inexact-feasible QIPM using a
QR-based nullspace representation (IF-QIPM-QR).
The latter two formulations employ a nullspace
representation of the Newton directions, following the
same underlying feasibility-preserving principle as
the earlier OSS-based approach of
\cite{Augustino2021SOCO}.

Dalzell et al. also discuss alternative search directions,
including the Nesterov--Todd direction, through scaling
transformations of the second-order cones. However,
their main implementation and resource analysis focus
on the II-QIPM formulation, which does not preserve
primal and dual feasibility exactly and therefore does
not enjoy the same short-step convergence guarantees
as the feasible variants. 
Furthermore, the complexity of these methods remains
sensitive to the conditioning of the Newton linear
systems and the precision required by quantum state
tomography. Dalzell et al. investigate row-normalization
preconditioning, which can improve the condition number of the Newton systems but does not establish a
uniform bound on them as the iterates approach optimality.

 Harkness et al.~\cite{harkness2026analysis} developed an iterative refinement (IR) method for solving linear systems of equations with the use of a quantum linear systems oracle, defined by the combined use of the QLSA from \cite{dalzell2024shortcut}, with a quantum state tomography algorithm (such that the method outputs classical solution vector). In the context of linear systems, IR works in the following manner; given some initial solution, a series of \textit{refining problems} are constructed and solved. The solution to each refining problem acts as a correction to the error of the current solution with respect to the original linear system, and the authors in \cite{harkness2026analysis} prove that a linear combination of the current solution with the correction provides a more precise solution to the original linear system. Consequently, each call to their quantum linear systems oracle can be carried out in fixed precision $\xi$, and consequently, a $\hat{\xi}$-precise solution (where $0 < \hat{\xi} \ll \xi$) to the original problem can be obtained in $\Ocal(\log(\hat{\xi})/\log (\xi))$ iterations, i.e. $\tilde{\Ocal}(1)$. It is further shown in \cite{mohammadisiahroudi2022efficient, mohammadisiahroudi2021inexact, Mohammadisiahroudi2025Improvements} how these results can induce speedups for QIPMs. In this context, the quantum oracle is used to obtain a classical description of the solution to the Newton linear system, which improves the complexity of the IF-QIPM for SDO of \cite{augustino2021quantum} to
$$ \tilde{\Ocal}\left( n^{2.5} \theta_{NT} \kappa + n^4 \right),$$
where $\theta_{NT}$ is an upper bound on the Frobenius norms of the Newton linear system coefficient matrices that arise over the course of the algorithm.\footnote{In other words, $\theta$ is the largest observed normalization factor.} This $\tilde{\Ocal}\left( \frac{\kappa}{\epsilon} \right)$ improvement implies an exponential speedup for QIPMs applied to SDO \cite{mohammadisiahroudi2025quantum}.

 The time complexity of all mentioned QIPMs depends on the condition number of the Newton system, and it is well known that the condition number of Newton system may goes to infinity as approaching to optimal solution. Thus, there is no constant bound for it \cite{mohammadisiahroudi2021inexact}. In addition, the QIPM's complexity depends on $\frac{1}{\epsilon}$ linearly, meaning that QIPMs could be expensive for a precise optimal solution. Mohammadisiahroudi et al.~\cite{mohammadisiahroudi2022efficient} used an iterative refinement scheme to improve the complexity of QIPMs for solving LO with respect to condition number and error. In \cite{mohammadisiahroudi2021inexact}, Mohammadisiahroudi et al.\ propose an IF-QIPM with Iterative Refinement that can solve LO problems in $\Ocal(n^{2.5}L\kappa_A)$ time, where $n$ is a number of variables, $L$ is length of input data and $\kappa_A$ is the condition number of the input coefficient matrix. This algorithm improves over the classical bound $\Ocal(n^3L)$ for solving LO problems. Note that the quantum algorithm is not dependent on the condition number of the Newton system, but on the condition number of $A$, which is constant.  Recently, Mohammadisiahroudi et al.
\cite{Mohammadisiahroudi2025OptimalScaling}
proposed an almost-exact QIPM, based on quantum dual log barrier method of \cite{wu2026quantum}, combining inner and outer iterative refinement and performs matrix-vector
operations using quantum subroutines.  Their
framework improves the overall dependence on
the problem dimension \cite{mohammadisiahroudi2025quantumPurdue}.
In another direction,
Apers and Gribling \cite{Apers2026QuantumLP}
developed a quantum interior-point algorithm
for linear optimization that accelerates the
approximation of the barrier Hessian and
gradient, obtaining sublinear dependence on
the number of constraints for tall linear
programs.

These developments demonstrate
several distinct approaches to improving the
complexity of QIPMs, although their analyses
do not directly establish the corresponding
results for general SOCO.
More recently, Franco Garrido et al.
\cite{FrancoGarrido2025SOCO} developed quantum and
classical algorithms for SOCO based on the
multiplicative weights update method. Unlike QIPMs,
their approach does not follow the central path or
require solving Newton linear systems. Instead, it
exploits the structure of second-order cones to
improve upon the complexity of directly applying
general-purpose quantum semidefinite optimization
algorithms to SOCO. Their work provides an
alternative quantum approach to SOCO, with
different complexity dependencies and algorithmic
assumptions from QIPM-based methods.

\subsection{Contributions}

In this paper, we develop an improved inexact-feasible quantum
interior-point method (IF-QIPM) for SOCOPs, building upon the framework introduced in our
unpublished technical report \cite{Augustino2021SOCO}.
While the original framework established how to preserve primal
and dual feasibility in the presence of errors due to quantum state tomography, its
computational complexity remained sensitive to the condition
numbers of the Newton systems and the desired solution accuracy.
The present work addresses these limitations through a novel
IR framework for SOCO, improved quantum
linear algebra subroutines, and a refined complexity analysis.
Our main contributions are summarized as follows.

\begin{enumerate}

\item \textbf{A novel IR framework for SOCO.}
We develop an outer IR scheme for
second-order cone optimization that is of independent interest
in classical optimization.
The proposed framework constructs a sequence of shifted and
scaled SOCOPs, each of which needs to be solved only to a
fixed, moderate accuracy. We establish that the resulting
sequence of primal-dual solutions preserves feasibility
and achieves progressively higher accuracy, with a
geometric reduction in the optimality gap.
Consequently, an arbitrarily accurate solution can be
obtained through a logarithmic number of refinement
iterations while maintaining a fixed accuracy requirement
for each inner SOCOP solve. When combined with our IF-QIPM, this framework improves
the dependence on the target accuracy from polynomial
in $1/\epsilon$ to polylogarithmic in $1/\epsilon$,
yielding an exponential improvement in the precision
parameter over the previous QIPM framework.

\item \textbf{Improved quantum linear-algebra subroutines
and Newton-system solution.}
We incorporate recent advances in quantum linear system
algorithms and quantum iterative refinement, following
Harkness et al.~\cite{harkness2026analysis}, into the
IF-QIPM framework for SOCO.
In particular, we employ an improved quantum linear system
solver together with quantum state tomography and an inner
iterative-refinement procedure to obtain classical estimates
of the Newton directions using fixed-precision quantum
subroutines. We further develop and analyze the block-encoding
construction of the Newton systems associated with the
Monteiro--Zhang family of search directions.
These improvements reduce the precision requirements
of the quantum subroutines and yield a sharper analysis
of the quantum computational complexity.

\item \textbf{A new condition-number analysis for SOCO QIPMs.}
A fundamental limitation of existing QIPMs is their
dependence on the condition numbers of the Newton linear
systems, which can become increasingly ill-conditioned
as the iterates approach optimality.
We investigate the conditioning of the orthogonal
subspaces system for SOCO and establish bounds that
relate its condition number to the problem data and
the central-path parameter.
By combining this analysis with our outer
iterative-refinement framework, we avoid solving
Newton systems arbitrarily close to the optimal
solution. Instead, each inner IF-QIPM is terminated
at a fixed accuracy, allowing the condition-number
bound to be expressed in terms of the conditioning
of fixed problem data rather than the target
optimality tolerance.
This approach removes the explicit dependence on
the condition numbers of increasingly ill-conditioned
Newton systems from the final complexity bound and
provides a new mechanism for controlling conditioning
in QIPMs for SOCO.

\item \textbf{Improved overall quantum complexity.}
Combining the above developments, we obtain an
inexact-feasible QIPM with iterative refinement for
SOCO whose overall computational complexity is
\begin{equation*}
    \tilde{\Ocal}\left(
        \sqrt{n}\left(K\kappa_A^2+K^2\right)
    \right),
\end{equation*}
where $n$ denotes the number of second-order cones,
$K$ is the total number of optimization variables,
and $\kappa_A$ denotes the condition number of the
constraint matrix. The $\tilde{\Ocal}$ notation suppresses polylogarithmic
factors, including the dependence on the inverse
target accuracy. Our complexity bound
has no polynomial dependence on $1/\epsilon$ and
replaces the dependence on the condition numbers
of the Newton systems with dependence on the
conditioning of the input constraint matrix. These improvements provide a substantially stronger
theoretical complexity guarantee than the original
SOCO QIPM framework. 

\end{enumerate}

Our results extend the earlier inexact-feasible
QIPM framework for SOCO in two fundamental directions:
a new iterative-refinement methodology for conic
optimization and an improved quantum implementation
with substantially reduced dependence on precision
and conditioning.

The remainder of the paper is organized as follows.
Section~\ref{s:qls} introduces the quantum linear-algebra
tools and iterative-refinement techniques used in our
algorithm. Section~\ref{s:cip} reviews classical
interior-point methods for SOCO, while
Section~\ref{s:tech} establishes the technical results
needed for the analysis of inexact Newton directions.
Section~\ref{s:qipa} presents the IF-QIPM and its
convergence and complexity analysis.
We subsequently introduce the iterative-refinement
framework for SOCO and establish the overall
complexity of the resulting algorithm.
Finally, Section~\ref{s:con} concludes the paper.

\section{Preliminaries} \label{s:qls}
For $a \in \R{n}$, we denote its amplitude encoding by
$\ket{a}$, defined as
$$ \ket{a} = \frac{1}{\|a\|} \sum_{j \in [n]} a_j \ket{j}.$$ Notice
that $\ket{a}$ is a $(\log n)$-qubit state; we assume that the sizes
of all spaces are powers of 2 for simplicity. All logarithms are base
2. 

Throughout the paper, we partition $x \in \R{K}$ into
$n$ blocks $x=(x_1,\ldots,x_n)$, where
$K=\sum_{i=1}^n k_i$ and $x_i\in\R{k_i}$.
Each block is further written as
$x_i=(x_{i0},x_{i1})$, where $x_{i0}\in\R{}$
is a scalar and $x_{i1}\in\R{k_i-1}$ is a vector.
We use the same notation for other block-partitioned
vectors, such as $s$.

The smallest and largest singular values of a matrix $A$ are denoted $\sigma_{\min}(A), \sigma_{\max}(A)$, and the smallest and largest eigenvalues are denoted $\lambda_{\min}(A), \lambda_{\max}(A)$. The condition number of $A$ is $\kappa(A) = \frac{\sigma_{\max}(A)}{\sigma_{\min} (A)}$. 

Throughout, $\tilde{\Ocal}(\cdot)$ suppresses factors that are polylogarithmic in the dimension, the condition number, and the inverse precision of the quantity being bounded. Every quantum subroutine discussed below succeeds with probability at least $1 - \delta$ at a cost that scales as $\Ocal(\operatorname{polylog}(1/\delta))$; following \cite{harkness2026analysis}, we do not track this dependence explicitly. 

In this section we collect the quantum linear-algebra tools used in the remainder of the paper: block encodings (Section~\ref{ss:BE}), a quantum linear system algorithm (Section~\ref{ss:QLSA}), quantum state tomography (Section~\ref{ss:tomo}), and the quantum linear systems oracle and iterative refinement scheme of Harkness et al.~\cite{harkness2026analysis} (Sections~\ref{ss:oracle}--\ref{ss:IR}). Our algorithm only ever applies these tools in the presence of QRAM, so we state each result in the QRAM input model and refer the reader to \cite{harkness2026analysis} for the corresponding statements under sparse-access and LCU input models, and for all proofs.

\subsection{Block encodings}\label{ss:BE}
The material in this section is taken from \cite{chakraborty2018power, gilyen2019quantum, harkness2026analysis},
which provide improvements over the framework discussed in
\cite{kerenidis2016quantum,kerenidis2020quantum}.

\begin{definition}[Block encoding]
  \label{def:qramblockenc}
Let $A \in \C{2^w \times 2^w}$ be a $w$-qubit operator. Then, a $(w + a)$-qubit unitary $U$ is an $(\alpha, a, \delta)$-block encoding of $A$ if $ U = \begin{pmatrix}
\widetilde{A} & \cdot \\
\cdot & \cdot
\end{pmatrix}$,
such that $$\| \alpha \widetilde{A} - A \| \leq \delta.$$ If $\delta = 0$ we simply say that $U$ is an $(\alpha, a)$-block encoding of $A$. The quantity $\alpha \geq 1$ is called the subnormalization factor, and $a$ is the number of ancilla qubits.
\end{definition}

Since $U$ is unitary, $\|\widetilde{A}\| \leq 1$ and so a block encoding is only possible for matrices with $\|A\| \leq \alpha$; the subnormalization factor $\alpha$ accounts for the rescaling. The next lemma formalizes the construction of block encodings for matrices stored in QRAM. We do not provide details on the necessary data structure,
referring the reader to \cite{chakraborty2018power} for an extensive
discussion on this topic.
\begin{lemma}[Lemma 50 in \cite{gilyen2019quantum}]
  \label{prop:qramblockenc}
  Let $A \in \C{m \times m}$ with $m = 2^w$ and $\delta > 0$. If $A$ is stored in a QRAM data structure, then there exist
    unitaries $U_R$ and $U_L$ that can be implemented using
    $\Ocal(\textup{poly}(w \log \frac{1}{\delta}))$ accesses to QRAM and additional gates, such that
    $U^{\dag}_RU_L$ is an $(\|A\|_F, w + 2, \delta)$-block encoding of
    $A$.
\end{lemma}

Block encodings allow us to carry out many useful matrix arithmetic operations, such as linear combinations and matrix products, while only incurring polylogarithmic cost in the problem dimensions. Taking linear combinations of block encodings requires the use of a state preparation pair, which we define next.

\begin{definition}[State preparation pair]
Let $y \in \mathbb{C}^m$ and $\| y \|_1 \leq \beta$. The pair of unitaries $(P_L, P_R)$ is called a $(\beta, p, \delta)$-state-preparation-pair if $P_L \ket{0}^{\otimes p} = \sum_{j = 0}^{{2^p} - 1} c_j \ket{j}$ and $P_R \ket{0}^{\otimes p} = \sum_{j = 0}^{{2^p} - 1} d_j \ket{j}$ such that $\sum_{j=0}^{m-1} | \beta (c_j^* d_j) - y_j | \leq \delta$ and for all $j \in \{m, \dots, 2^p -1\}$ we have $c_j^* d_j = 0$.
\end{definition}

\begin{proposition}[Lemma 52 in \cite{gilyen2019quantum}]
  \label{prop:lincombblock}
  (Linear combination of block-encoded matrices) Let $A = \sum_{j=0}^{m-1} y_j A^j$ be
  a $w$-qubit operator, where $A^j$ are matrices. Suppose $(P_L, P_R)$
  is a $(\beta, p, \delta_1)$-state-preparation pair for $y$, $W =
  \sum_{j=0}^{m-1} \ket{j}\bra{j}\otimes U_j + ((I - \sum_{j=0}^{m-1}
  \ket{j}\bra{j}) \otimes I_a \otimes I_w)$ is a $(w + a + p)$-qubit
  unitary with the property that $U_j$ is an $(\alpha, a,
  \delta_2)$-block encoding of $A^j$. Then we can implement an
  $(\alpha\beta, a+p, \alpha \delta_1 + \alpha \beta
  \delta_2)$-block encoding of $A$ with a single use of $W, P_R$ and
  $P_L^{\dag}$.
\end{proposition}

The following proposition is critical to the efficiency of our QIPM, and establishes that one can construct a block encoding of a product of two block-encoded matrices at the cost of polylogarithmic overhead in the dimension.
\begin{proposition}[Lemma 4 in  \cite{chakraborty2018power}]
  \label{prop:product}
  (Product of block-encoded matrices)
If $U_A$ is an $(\alpha, a, \delta)$-block encoding of a $w$-qubit operator $A$, and $U_B$ is a $(\beta, p, \xi)$-block encoding of a $w$-qubit operator $B$, then $(I_p \otimes U_A)(I_a \otimes U_B)$ is an $(\alpha \beta, a+p, \alpha \xi + \beta \delta)$-block encoding of $AB$.
\end{proposition}

The block encoding of Lemma~\ref{prop:qramblockenc} applies to any matrix stored in QRAM, at the price of a subnormalization factor equal to its Frobenius norm. For the arrowhead matrices $\mat (x)$ defined in \eqref{e:3}, which enter the Newton linear system of Section~\ref{ss:solve} through $\widetilde{X}$ and $\widetilde{S}$, one can do better: since $x$ is available classically in every iteration, $\mat (x)$ admits a block encoding whose subnormalization factor is its largest eigenvalue \eqref{e4}. The next lemma formalizes this fact. Unlike the other results in this section it is new, and its proof is given in Appendix~\ref{s:Appendix}.

\begin{lemma}[Block encoding of arrowhead matrices]
  \label{lem:arwblockenc}
  Let $x = (x_1, \dots, x_n) \in \Kcal$ with $x_i = (x_{i0}, x_{i1}) \in \R{} \times \R{k_i - 1}$, let $\mat (x)$ be as in \eqref{e:3}, and let $\delta > 0$ and
  $$ \alpha = \max \left\{ 1, \lambda_{\max} (\mat (x)) \right\} = \max \left\{ 1, \max_{i \in [n]} \left( x_{i0} + \| x_{i1} \| \right) \right\}.$$
  If $x$ is stored in a QRAM data structure, then an $(\alpha, 3, \delta)$-block encoding of $\mat (x)$ can be implemented using $$\Ocal(\textup{polylog}(K\alpha/\delta))$$ accesses to QRAM and additional gates.
\end{lemma}

The construction rests on the observation that each block $X_i$ of $\mat (x)$ is a linear combination of three unitaries. For $i \in [n]$ with $x_{i1} \neq 0$, let
$$ \ket{\psi_i^{\pm}} = \frac{1}{\sqrt{2}} \left( \ket{0} \pm \ket{(0, x_{i1})} \right),$$
where $\ket{(0, x_{i1})}$ is the amplitude encoding of $(0, x_{i1}) \in \R{k_i}$. Then
$$ X_i = x_{i0} I + \frac{\| x_{i1} \|}{2} \left( I - 2 \ket{\psi_i^{-}}\bra{\psi_i^{-}} \right) - \frac{\| x_{i1} \|}{2} \left( I - 2 \ket{\psi_i^{+}}\bra{\psi_i^{+}} \right),$$
and the absolute values of the coefficients sum to $x_{i0} + \| x_{i1} \| = \lambda_{\max} (X_i)$. Both reflections are obtained from a single application of a unitary $V_x$ that, controlled on the cone index $i$, maps $\ket{0}$ to $\ket{\psi_i^{+}}$, together with its inverse, since $\ket{\psi_i^{-}}$ differs from $\ket{\psi_i^{+}}$ only in the sign of the amplitude of $\ket{0}$. The three terms are then combined in the manner of Proposition~\ref{prop:lincombblock}, with a state-preparation pair controlled on $i$. For comparison, Lemma~\ref{prop:qramblockenc} yields the subnormalization factor
$$ \| \mat (x) \|_F = \left( \sum_{i \in [n]} \left( k_i x_{i0}^2 + 2 \| x_{i1} \|^2 \right) \right)^{1/2},$$
which can exceed $\lambda_{\max} (\mat (x))$ by a factor of up to $\sqrt{K}$. We note that a block encoding of arrowhead matrices also appears in \cite{FrancoGarrido2025SOCO}, for the setting in which the defining vector has the form $A^{\top} y$ and is accessed only through $A$ and $y$; the subnormalization factor obtained there is $2 \| y \|_1$.

\subsection{Quantum linear system algorithms}\label{ss:QLSA}
Given a block encoding of a matrix $M$ and a unitary that prepares $\ket{v}$, a quantum linear system algorithm (QLSA) prepares a quantum state close to $\ket{M^{-1} v}$. Following \cite{harkness2026analysis}, we use the QLSA of Dalzell \cite{dalzell2024shortcut}, which has optimal asymptotic dependence on the condition number and the precision.
\begin{theorem}[Adapted from Theorem 4 in \cite{dalzell2024shortcut}; see Theorem 3.7 in \cite{harkness2026analysis}]
  \label{thm:qlsa}
  (Complexity of QLSA) Let $M \in \R{d \times d}$ have all of its nonzero singular values in the interval $[\frac{1}{\kappa}, 1]$, and let $v \in \R{d}$ with $\|v\| = 1$ be in the column space of $M$. Let $U_M$ be an $(\alpha, a)$-block encoding of $M$, and let $U_v$ be a state-preparation unitary for $\ket{v}$. Let $u$ denote the unique vector of minimum norm satisfying $Mu = v$, and fix $\xi > 0$. Then there is a quantum algorithm that prepares a state $\xi$-close to $\ket{u}$ using
  $$\Ocal\left(\alpha\kappa \log \frac{1}{\xi}\right)$$
  queries to $U_M$, $U_v$, their inverses and controlled versions, and $\tilde{\Ocal}(\alpha\kappa)$ additional gates.
\end{theorem}
Note that Theorem~\ref{thm:qlsa} assumes an exact $(\alpha, a)$-block encoding of $M$. The block encodings we construct in Section~\ref{ss:solve} via Lemma~\ref{prop:qramblockenc} and Propositions~\ref{prop:lincombblock}--\ref{prop:product} are only approximate; we address this in Section~\ref{ss:oracle}.

\subsection{Quantum state tomography}\label{ss:tomo}
Given that we use a QLSA to solve the Newton linear system in every iteration, the solutions we obtain are encoded as the quantum states $\ket{\Delta z \circ \Delta y}$. As discussed in \cite{augustino2021quantum, kerenidis2020quantum}, progression between iterates of the QIPM is conducted classically, and thus we require a classical estimate of the solution. There are many tomography algorithms capable of performing this task (e.g.,
\cite{keyl2006quantum, o2016efficient}); as in \cite{augustino2021quantum, harkness2026analysis}, we use the algorithm of van Apeldoorn et al.~\cite{van2021tomography}, which takes advantage of the fact that we have access to a unitary preparing the quantum state (and its inverse), and achieves optimal sample complexity for an $\ell_2$-norm estimate.
\begin{theorem}[\cite{van2021tomography}; see Theorem 3.8 in \cite{harkness2026analysis}]
\label{thm:euclidean_norm_tomo}
Let $\ket{\psi} = \sum_{j=0}^{d-1} y_j \ket{j}$ be a quantum state, $y \in \mathbb{C}^d$ the vector with elements $y_j$, and $U\ket{0} = \ket{\psi}$. If QRAM is available, there is a quantum algorithm that outputs $\tilde{y} \in \mathbb{R}^{d}$ such that $\| \Re(y) - \tilde{y}\|_2 \le \xi$ using $\Ocal(\frac{d}{\xi} \log d)$ applications of $U$ and $\Ocal(\frac{d}{\xi} \log \frac{d}{\xi})$ additional gates and accesses to QRAM.
\end{theorem}
If the imaginary part of $y$ is also needed, it suffices to run the algorithm a second time with additional phase gates, which does not affect the asymptotic complexity.

\subsection{A quantum linear systems oracle}\label{ss:oracle}
Combining a QLSA with tomography and a rescaling step yields a subroutine that returns a \textit{classical} solution to a linear system. We adopt the abstraction of \cite{harkness2026analysis}.
\begin{definition}[Quantum linear systems oracle; Definition 3.9 in \cite{harkness2026analysis}]\label{def:OLS}
Let $M \in \R{d \times d}$ be nonsingular with singular values in $[\frac{1}{\theta \kappa}, \frac{1}{\theta}]$ for some $\theta, \kappa \geq 1$, let $v \in \R{d}$ with $\|v\| = 1$, and let $\xi \in (0,1)$. The quantum linear systems oracle $O_{LS}(M, v, \xi)$ returns a classical vector $\bar{u} \in \R{d}$ satisfying
$$\| M \bar{u} - v \| \leq \xi.$$
\end{definition}
The oracle is implemented as follows \cite[Theorem 3.10]{harkness2026analysis}: the QLSA of Theorem~\ref{thm:qlsa} is used to prepare the state $\ket{u}$, $u = M^{-1}v$, and (via amplitude estimation) to estimate $\|u\|$ to relative precision $\Ocal(\xi)$; tomography (Theorem~\ref{thm:euclidean_norm_tomo}) is then applied to the circuit preparing $\ket{u}$ with precision $\frac{\theta\xi}{2\|u\|}$, and the resulting unit vector is rescaled by the norm estimate. The tomography precision must be scaled down by $\|u\| \leq \|M^{-1}\| \leq \theta \kappa$, which is the source of the quadratic dependence on $\kappa$ in the next result.
\begin{proposition}[Complexity of $O_{LS}$ in the QRAM input model; Corollary 3.11 in \cite{harkness2026analysis}]\label{theo: refining complexity}
    Let $M \in \R{d \times d}$ be nonsingular with singular values in $[\frac{1}{\kappa}, 1]$, and let $v \in \R{d}$ with $\|v\| = 1$. Suppose that $M$ and $v$ are stored in QRAM data structures, and let $\theta = \|M\|_F$ be the subnormalization factor of the block encoding of $M$ provided by Lemma~\ref{prop:qramblockenc}. Then $O_{LS}\left(\frac{M}{\theta}, v, \xi\right)$ can be implemented using
    $$\tilde{\Ocal} \left( \frac{\theta \, d \, \kappa^2}{\xi} \right)$$
    accesses to QRAM and additional quantum gates.
\end{proposition}
Note that since $\|M\| \leq 1$, we have $\theta = \|M\|_F \leq \sqrt{d}$; the assumption $\sigma_{\max}(M) \leq 1$ is without loss of generality, as it can be enforced by a classical rescaling of $(M, v)$ that leaves the condition number unchanged. We also note that Lemma~\ref{prop:qramblockenc} only provides a $(\theta, a, \delta)$-block encoding of $M$, whereas Theorem~\ref{thm:qlsa} assumes an exact one; as in the proof of \cite[Corollary 3.13]{harkness2026analysis}, an encoding error of $\delta \leq \frac{\xi}{8\kappa}$ suffices for $O_{LS}$ to meet the precision $\xi$ of Definition~\ref{def:OLS}, and since the cost of Lemma~\ref{prop:qramblockenc} is polylogarithmic in $1/\delta$ this does not affect the bound of Proposition~\ref{theo: refining complexity}.\label{rem:inexactBE}

\subsection{Iterative refinement for the LSP}\label{ss:IR}
Iterative refinement (IR) is a classical linear algebra technique that is used to obtain accurate solutions to linear systems of equations while using limited precision computations. Harkness et al.~\cite{harkness2026analysis} showed that IR can be combined with the oracle $O_{LS}$ so that every quantum subroutine runs at a \textit{fixed} precision $\xi$, while the classical solution is refined to an arbitrary precision $\tilde{\xi} \ll \xi$ through $\Ocal(\log(1/\tilde{\xi}))$ classical residual corrections. We summarize the scheme here, in the notation of this paper, and refer to \cite[Section 4]{harkness2026analysis} for the proofs.

Let $M \in \R{d \times d}$ be nonsingular with singular values in $[\frac{1}{\kappa}, 1]$, let $v \in \R{d}$, and let $\theta = \|M\|_F$. The algorithm works with the normalized system
$$ \widetilde{M} u = \tilde{v}, \qquad \widetilde{M} \gets \frac{M}{\theta}, \quad \tilde{v} \gets \frac{v}{\|v\|},$$
whose coefficient matrix has singular values in $[\frac{1}{\theta\kappa}, \frac{1}{\theta}]$, as required by Definition~\ref{def:OLS}. Starting from $u^{(0)} = 0$, at iteration $k$ it classically computes the residual
$$\varepsilon^{(k)} = \tilde{v} - \widetilde{M} u^{(k)}, $$
calls $O_{LS}$ on the normalized refining system
$$\widetilde{M} \pi^{(k)} \approx \frac{\varepsilon^{(k)}}{\|\varepsilon^{(k)}\|},$$
and uses the resulting correction $\pi^{(k)}$ to update $u^{(k+1)} \gets u^{(k)} + \|\varepsilon^{(k)}\| \pi^{(k)}$. Once $\|\varepsilon^{(k)}\| \leq \tilde{\xi}/\|v\|$, the algorithm terminates; undoing the normalization gives a solution $\tilde{u} = \frac{\|v\|}{\theta} u^{(k)}$ of the original system with $\|M \tilde{u} - v\| = \|v\| \, \|\widetilde{M} u^{(k)} - \tilde{v}\| \leq \tilde{\xi}$. The procedure is stated in full in Algorithm~\ref{a:iterative refinement for LS}.

\begin{algorithm}[tb]
\textbf{Input}: Coefficient matrix $M\in \R{d \times d}$ with singular values in $[\frac{1}{\kappa}, 1]$, right hand side vector $v \in \R{d}$, subnormalization factor $\theta$, error tolerances $0 < \tilde{\xi} \ll \xi < 1$. \\
\textbf{Output}: A classical vector $\tilde{u} \in \R{d}$ satisfying $\|M \tilde{u} - v\| \leq \tilde{\xi}$. \\
Normalize problem data $(\widetilde{M}, \tilde{v}) \gets \left( \frac{M}{\theta}, \frac{v}{\| v \|}\right)$.  \\
Choose $u^{(0)} \gets 0$ and $k \gets 0$. \\
Compute $\varepsilon^{(0)} \gets \tilde{v} - \widetilde{M} u^{(0)}$ and $\|\varepsilon^{(0)}\|$. \\
\textbf{while} $\| \varepsilon^{(k)} \| > \frac{\tilde{\xi}}{\|v\|}$
    \begin{enumerate}
        \item Classically compute the residual $\varepsilon^{(k)} \gets \tilde{v} - \widetilde{M} u^{(k)}$ and its norm $\|\varepsilon^{(k)}\|$, and store $\varepsilon^{(k)}$ in QRAM.
        \item $\pi^{(k)} \gets O_{LS}\left(\widetilde{M}, \frac{\varepsilon^{(k)}}{\|\varepsilon^{(k)}\|}, \xi\right)$, so that $\left\| \widetilde{M} \pi^{(k)} - \frac{\varepsilon^{(k)}}{\|\varepsilon^{(k)}\|} \right\| \leq \xi$.
        \item $u^{(k+1)} \gets u^{(k)} + \|\varepsilon^{(k)}\| \, \pi^{(k)}$.
        \item $k \gets k+1$.
    \end{enumerate}
    \textbf{end} \\
\textbf{Return} $\tilde{u} = \frac{\|v\|}{\theta} u^{(k)}$.
 \caption{Iterative Refinement for the Linear Systems Problem (Algorithm 4.1 in \cite{harkness2026analysis})}
 \label{a:iterative refinement for LS}
\end{algorithm}

The following three results from \cite{harkness2026analysis} establish, respectively, that the residuals of Algorithm~\ref{a:iterative refinement for LS} decrease geometrically, that the number of IR iterations depends only logarithmically on the target precision, and the total cost of the algorithm in the QRAM input model.
\begin{theorem}[Theorem 4.1 in \cite{harkness2026analysis}]\label{theo; II-LS}
   Let $u^{(k)}$ and $\varepsilon^{(k)}$, $k = 0, 1, \dots$, be the sequence of iterates and residuals produced by Algorithm~\ref{a:iterative refinement for LS}. Then for all $k \geq 0$,
    $$ \left\| \tilde{v} - \widetilde{M} u^{(k)} \right\| = \|\varepsilon^{(k)}\| \leq \xi^k.$$
\end{theorem}

\begin{corollary}[Corollary 4.2 in \cite{harkness2026analysis}]\label{theo: iteration complexity}
    Let $\xi \in (0,1)$ be fixed and $0 < \tilde{\xi} \ll \xi$. Then, Algorithm~\ref{a:iterative refinement for LS} terminates in at most
    $$\left\lceil \frac{\log(\|v\|/\tilde{\xi})}{\log(1/\xi)} \right\rceil = \Ocal \left(\log \left( \frac{\|v\|}{\tilde{\xi}} \right) \right)$$
    iterations.
\end{corollary}

\begin{remark}[Relative residual targets]\label{rem:relativeIR}
In Section~\ref{s:qipa}, the Newton linear system only needs to be solved to a \textit{relative} residual precision: we require $\|M\tilde{u} - v\| \leq \eta \|v\|$ for a fixed constant $\eta \in (0,1)$. Taking $\tilde{\xi} = \eta \|v\|$ in Corollary~\ref{theo: iteration complexity}, the number of IR iterations is $\lceil \log(1/\eta) / \log(1/\xi) \rceil$, a constant independent of $d$, $\kappa$, and $\|v\|$; thus, the polylogarithmic factors in $\|v\|/\tilde{\xi}$ that appear in Theorem~\ref{theo: final complexity} below are also constants in our setting.
\end{remark}

\begin{theorem}[cf.\ Theorem 5.1 in \cite{harkness2026analysis}]\label{theo: final complexity}
    Let $M \in \R{d \times d}$ be nonsingular with singular values in $[\frac{1}{\kappa}, 1]$, let $v \in \R{d}$, and let $\xi \in (0,1)$ be fixed. Suppose that $M$ and $v$ are stored in QRAM data structures, and let $\theta = \|M\|_F \leq \sqrt{d}$. Then Algorithm~\ref{a:iterative refinement for LS} outputs a classical vector $\tilde{u}$ satisfying
    $$\|M \tilde{u} - v \| \leq \tilde{\xi}$$
    using
    $$\tilde{\Ocal} \left(\theta \, d \, \kappa^2\right)$$
    accesses to QRAM and additional quantum gates, and
    $$\tilde{\Ocal} \left(\text{nnz}(M)\right)$$
    classical arithmetic operations, where $\text{nnz}(M) \geq d$ is the number of nonzero entries of $M$, and $\tilde{\Ocal}$ suppresses factors polylogarithmic in $d$, $\kappa$, and $\|v\|/\tilde{\xi}$.
\end{theorem}
The quantum cost follows from Proposition~\ref{theo: refining complexity} with $\xi$ fixed, multiplied by the iteration bound of Corollary~\ref{theo: iteration complexity}. The classical cost is dominated by the matrix-vector product $\widetilde{M}u^{(k)}$ required to form the residual in each iteration; writing $\varepsilon^{(k)}$ to a QRAM data structure costs an additional $\tilde{\Ocal}(d)$ classical operations per iteration \cite{kerenidis2016quantum}, which is dominated by $\text{nnz}(M)$. In particular, since all quantum subroutines run at the fixed precision $\xi$, the dependence of the overall cost on the final precision $\tilde{\xi}$ is only polylogarithmic.

\section{The Classical Interior Point Method for SOCOPs} \label{s:cip}
In this section, we provide a detailed overview of SOCOPs, the central path and a small neighborhood of the central path. 

\subsection{The Primal and Dual SOCOPs}
We consider the standard SOCOP which has the form 
\begin{align}\label{e:SOCO1}
    z_P = \min_{x} \left\{ \sum_{i = 1}^n c_i^{\top} x_i : \sum_{i = 1}^n A_i x_i = b,  x_i \in \Kcal_i, ~i \in [n] \right\}  
\end{align}
where $x_i \in \R{k_i}$, $i \in [n]$ are the variables, $b \in \R{m}$, $A_i \in \R{m \times k_i}$ and $c_i \in \R{k_i}$, $i \in [n]$, are the data, and $\Kcal_i$ is the second-order cone of dimension $k_i$ given by
$$ \Kcal_i = \left\{x_i = (x_{i0}, x_{i1}) \in \R{} \times \R{k_i -1} :x_{i0} - \| x_{i1}\| \geq 0 \right\}, \quad \forall i \in [n].$$ 
It is a well-known fact that second-order cones are self-dual; letting $\Kcal^*_i$ denote the dual cone of $\Kcal_i$, we have
$$\Kcal_{i}^* = \{s_i \in \R{k_i} : s_i^{\top} x_i \geq 0,~\forall x_i \in \Kcal_i \} = \Kcal_i\quad \forall i \in [n].$$ 
The dual problem associated with the primal problem is then
\begin{equation}\label{e:SOCOD2}
     z_D = \max_{y} \left\{ b^{\top} y : A^{\top}_i y + s_i = c_i,
     s_i \in \Kcal_{i}, \forall i \in [n]  \right\}.
\end{equation}

For notational convenience, we define the quantities
\begin{align*}
    &K = k_1 + \cdots + k_n, &\Kcal = \Kcal_1 \times \cdots \times \Kcal_n, \\
    &A = (A_1 A_2 \dots A_n) \in \R{m \times K}, &c = (c_1, \dots, c_n) \in \R{K}, \\
    &x = (x_1, \dots, x_n) \in \R{K} , &s = (s_1, \dots, s_n) \in \R{K},
\end{align*}
and the primal and dual feasible sets:
$$
    \Pcal =  \left\{ x \in \Kcal  : A x =b  \right\},   \quad
    \Dcal =  \left\{ (s,y) \in  \Kcal \times \R{m} : A^{\top} y + s = c
       \right\}.
$$
Without loss of generality we assume that $m \leq K$ and $\rank (A) = m$. Using these quantities, the primal and dual SOCO problems \eqref{e:SOCO1} and \eqref{e:SOCOD2} can be rewritten as
\begin{align}
    z_P  &= \min_{x} \left\{ c^{\top} x : A x =b,  x \in \Kcal \right\},  \tag{$P$}\label{e:SOCO} \\
     z_D &= \max_{y} \left\{ b^{\top} y : A^{\top} y + s = c, s \in \Kcal   \right\} \tag{$D$}. \label{e:SOCOD}
\end{align}
Continuing along this line, the sets of \textit{interior feasible solutions} of \eqref{e:SOCO} and \eqref{e:SOCOD} are:
$$
    \Pcal^0 \equiv  \left\{ x: Ax = b, x \in \interior{(\Kcal)} \right\}, \quad
    \Dcal^0 \equiv  \left\{ (y,s) : A^{\top} y + s = c, ~s  \in \interior{(\Kcal)} \right\},
$$
respectively, where $\interior{(\Kcal)}$ denotes the interior of $\Kcal$.

Without loss of generality, we assume that there exists a strictly feasible point $(x^0, s^0, y^0)$ such that $\Pcal^0 \times \Dcal^0 \neq \emptyset$, i.e., the Interior Point Condition (IPC) is satisfied \cite{andersen2003implementing}. This is mild assumption; one can easily cast the original SOCOP as a slightly larger one via the self-dual embedding model, for which a strictly feasible solution can be obtained in a straightfoward manner. See Andersen, Roos, and Terlaky \cite{andersen2003implementing} for more details. With the IPC satisfied, it follows that one can obtain optimal solutions to \eqref{e:SOCO} and \eqref{e:SOCOD} by solving the system
$$
    x^{\top} s = 0, ~~Ax = b,~~ A^{\top} y  + s = c,
$$
for $(x, s, y) \in \Kcal \times \Kcal\times \R{m}$. 

\subsection{Euclidean Jordan algebra, the central path and Newton directions}

From here we develop the primal-dual interior point method studied in this paper using the Euclidean Jordan algebra associated with second-order cones following \cite{monteiro2000polynomial}. The Euclidean Jordan algebra for the second-order cone $\Kcal_i$ is defined by a bilinear operation $\circ: \R{k_i} \times \R{k_i} \to \R{k_i}$: 
$$ x_i \circ s_i = \left( x_i^{\top} s_i,~ x_{i0} s_{i1} + s_{i0} x_{i1}\right), ~\forall x_i, s_i \in \R{k_i},$$
where the unit element is given by $e_i = (1, 0, \dots, 0)$. The natural extension of the algebra for $\Kcal_i$ to $\Kcal = \Kcal_1 \times \dots \times \Kcal_n$ is defined as
$$ x \circ s = (x_1 \circ s_1 , \dots, x_n \circ s_n ), ~\forall x, s \in \R{K},$$
with unit element $e \equiv (e_1, \dots, e_n)$. Further, for $x \in \R{K}$, we let $\mat (x)$ denote the matrix $\diag (X_1, \dots X_n)$ where
\begin{equation}\label{e:3}
    X_i = \begin{pmatrix}
    x_{i0} & x^{\top}_{i1} \\
    x_{i1} & x_{i0} I
    \end{pmatrix},~~i = 1, \dots, n.
\end{equation}
It follows trivially that
$$ x \circ s = \mat (x) s = \mat (s) x.$$
Further, $\mat (x)$ is a symmetric matrix, with its smallest and largest eigenvalues defined as
\begin{subequations}\label{e4}
\begin{align}
    \lambda_{\min} (\mat (x)) &= \min \left\{x_{i0} - \| x_{i1} \| :i  \in [n] \right\}\\
    \lambda_{\max} (\mat (x)) &= \max \left\{x_{i0} + \| x_{i1} \| :i  \in [n] \right\}.
\end{align}
\end{subequations}
respectively. For more details, see Lemma 2.13 of \cite{tsuchiya1999convergence}. Observe that $\mat (x)$ is symmetric positive semidefinite if and only if $x \in \Kcal$, and symmetric positive definite if and only if $x \in \interior{(\Kcal)}$. 

We can define the central path of our primal-dual SOCO pair \eqref{e:SOCO}-\eqref{e:SOCOD} as the set of solutions $(x, s, y) \in \Kcal \times \Kcal\times \R{m}$ that solve
\begin{equation}\label{e:CentralPath}
    x \circ s = \nu e~~ Ax = b,~~ A^{\top} y  + s = c, 
\end{equation}
for all $\nu > 0$. When combined with our assumption that $A$ has full row rank, the IPC implies that \eqref{e:CentralPath} has a unique solution $(x, s, y) = (x_{\nu}, s_{\nu}, y_{\nu}) \in \interior{(\Kcal)} \times \interior{(\Kcal)} \times \R{m}$.  Furthermore, this solution $(x_{\nu}, s_{\nu}, y_{\nu})$ depends on $\nu > 0$ both continuously and analytically, and as $\nu \to 0$, we obtain an optimal solution to the primal-dual SOCOP \cite{monteiro2000polynomial}. 

We outline a classical IPM for SOCOPs in Algorithm \ref{a:CIPM}. The algorithm begins with an initial solution pair $(x^{(0)}, s^{(0)}, y^{(0)})$ which is strictly feasible for the SOCO primal and dual problems \eqref{e:SOCO} and \eqref{e:SOCOD}, i.e., $(x^{(0)}, s^{(0)}, y^{(0)}) \in \Pcal^0 \times \Dcal^0$. Moreover, this initial solution has a duality gap of 
$$ x^{(0)^{\top}} s^{(0)} = \mu^{(0)} n,$$
and a distance to the central path of 
$$ d (x, s) \leq \gamma \mu^{(0)} $$
for some $\gamma \leq (0,1)$. Later in this section, we present suitable choices for $d(x,s)$, which in turn allow us to define various neighborhoods of the central path. 

In each iteration of the classical (exact-feasible) IPM for SOCOPs presented in \cite{monteiro2000polynomial}, one seeks to solve the Newton linear system 
\begin{equation}\label{e:NewtonClassical} 
S \Delta x + X \Delta s = \sigma \mu e - Xs, \quad
A^{\top} \Delta y + \Delta s = c - s - A^{\top} y,\quad
A \Delta x = b - Ax,    
\end{equation}
for $(\Delta x, \Delta s, \Delta y)$, where $X \equiv \mat (x)$, $S \equiv \mat (s)$, and $\mu \equiv \mu(x,s) = x^{\top}s/n$. Further, a solution $(\Delta x, \Delta s, \Delta y)$ to the system \eqref{e:NewtonClassical} is the so called AHO direction. 

Finally, letting $\mu^{\prime} = \mu (x^{\prime}, s^{\prime})$, we update the solutions for the subsequent iterate using the rule:
$(x, y, s) = (x + \Delta x, s + \Delta s, y + \Delta y)
$ and update $\mu$ accordingly, setting $ (x + \Delta x)^{\top} (s + \Delta s) = \mu^{\prime} n.$ Once $\mu$ has been reduced to or below a desired optimality tolerance $\epsilon > 0$, we can conclude that the central path parameter has been sufficiently reduced, at which point Algorithm \ref{a:CIPM} terminates and reports the optimal solution $(x^*, s^*, y^*)$. 
\begin{algorithm} 
Choose constants $\gamma \in (0,1/3)$, $\epsilon \in (0,1)$ and $\delta \in (0,1)$; \\
Set $\sigma = 1 - \delta / \sqrt{2n}$;\\
Choose initial point $(x^{(0)}, s^{(0)}, y^{(0)}) \in \Ncal_2 (\gamma)$ \\
Set $\mu^{(0)} = \mu(x^{(0)}, s^{(0)})$ \\
\textbf{while} $\mu > \epsilon$: 
    \begin{enumerate}
        \item Solve the Newton linear system to obtain $(\Delta x, \Delta y, \Delta x)$
        \item Update solution
        \begin{align*}
            x &\leftarrow x + \Delta x \quad s \leftarrow s + \Delta s \quad y \leftarrow y + \Delta y
        \end{align*}
        \item $\mu = \mu(\alpha)$
    \end{enumerate} 
 \caption{Classical interior point method for SOCOPs}
 \label{a:CIPM}
\end{algorithm}

\subsection{The Nullspace Representation of the Newton Linear System}\label{ss:Nullspace}
In \cite{kerenidis2019quantum}, it is assumed that the Newton linear system
$$
S \Delta x + X \Delta s = \sigma \mu e - Xs, \quad
A^{\top} \Delta y + \Delta s = 0, \quad 
A \Delta x = 0,
$$
can be solved exactly using a quantum computer for $(\Delta x, \Delta s, \Delta y)$. Applying quantum state tomography to extract a classical estimate of the solution obtained via QLSA introduces noise to the classical representation, which will only satisfy 
$$
S \Delta x + X \Delta s  = \sigma \mu e - Xs + \xi_c, \quad
A^{\top} \Delta y + \Delta s = \xi_d, \quad
A \Delta x = \xi_p,
$$
where $(\xi_c, \xi_d, \xi_p)$ are the quantum errors. Therefore there is no guarantee that the classical estimates obtained over the course of the algorithm satisfy primal or dual feasibility. This of course invalidates the primal-dual IPM framework they employ. Rather, consider the following system in which there is some error in the complementary equation but primal and dual feasibility are satisfied exactly:
$$
S \Delta x + X \Delta s = \sigma \mu e - Xs + r,\quad 
A^{\top} \Delta y + \Delta s = 0,\quad
A \Delta x = 0,
$$
where $r \in \R{K}$ is a residual term. 

As it turns out, the constraints stipulating primal and dual feasibility have a useful interpretation, which the authors in \cite{augustino2021quantum} showed can be leveraged to overcome the challenges that arise in quantizing QIPMs on noisy quantum devices. For primal-dual feasible solution we have $x \in \Ncal (A)$ and $s \in \Rcal(A)$, where $\Ncal (A)$ and $\Rcal (A)$ denote the nullspace and rowspace of $A \in \R{m \times K}$, respectively. Therefore, following \cite{augustino2021quantum}, if we can obtain bases $\Bcal_{\Ncal}$ and $\Bcal_{\Rcal}$ of $\Ncal (A)$ and $\Rcal(A)$, respectively, we can redefine the primal and dual search directions $\Delta x$ and $\Delta s$ as linear combinations of the basis elements.  

Due to our assumption that $A$ has full row rank, we can choose $\Bcal_{\Rcal} = [A_1^{\top}, \dots, A_n^{\top}]$ as our basis for the rowspace of $A$. One can obtain a basis $\Bcal_{\Ncal}$ of $\Ncal (A)$ in a variety of ways. One can employ Gaussian elimination or a QR-factorization of $A$; defined as 
$$ A^{\top} = \begin{bmatrix} Q_1 & Q_2 \end{bmatrix} \begin{bmatrix} R \\ 0 \end{bmatrix},$$
in which case the columns of $Q_2$ constitute a basis for $\Ncal (A)$. Given the classical overhead associated with these Gaussian elimination and QR-factorization, we point out if the problem is in the ``canonical" form (inequalities instead of equalities), then $\Bcal_{\Ncal}$ can be obtained trivially, as both the nullspace and range space can be constructed directly from the coefficient matrix. Namely, we could equivalently construct our Newton system via the Self-Dual embedding model, in which case the matrix $\Bcal_{\Ncal}$ can be constructed trivially from the coefficient matrix (i.e., without needing factorization or Gaussian elimination). 

Having obtained $\Bcal_{\Rcal}$ and $\Bcal_{\Ncal}$, we set
\begin{subequations}\label{e:DirectionCompute}
\begin{align}
    \Delta s &= \Bcal_{\Rcal} \Delta y =  - A^{\top} \Delta y, \label{e:DirectionComputeA}\\
    \Delta x &= \Bcal_{\Ncal} \Delta z. \label{e:DirectionComputeB}
\end{align}
\end{subequations}
Hence, if we are using the AHO direction, substituting these expressions for $\Delta x$ and $\Delta s$ into the complementrarity equation, at each iteration of our IF-QIPM for SOCOP, we can simply solve: 
\begin{equation}\label{e:NewtonQ}
\begin{bmatrix}
    S \Bcal_{\Ncal} &- X A 
\end{bmatrix}
\begin{bmatrix}
    \Delta z\\
    \Delta y
\end{bmatrix}
= \sigma \mu e - Xs.
\end{equation}

The next result formalizes how solving \eqref{e:NewtonQ} guarantees that primal and dual feasibility to be satisfied. 

\begin{proposition}
  Let $(x,s,y) \in \Pcal^0 \times \Dcal^0$ be given, and let $(\overbar{\Delta z}, \overbar{\Delta y})$ be a classical estimate of the solution to \eqref{e:NewtonQ} where $(\overbar{\Delta z}, \overbar{\Delta y}) = (\Delta z + \xi_z, \Delta y + \xi_y)$, and $\xi_z$ and $\xi_y$ are the error terms of the system \eqref{e:NewtonQ}. Letting $\overbar{\Delta x}$ and $\overbar{\Delta s}$ be given by \eqref{e:DirectionComputeA} and \eqref{e:DirectionComputeB}, for any stepsize $\alpha$ we have 
  $$ A(x + \alpha \overbar{\Delta x}) = b,~\text{and}~A^{\top} (y + \alpha \overbar{\Delta y}) + (s + \alpha \overbar{\Delta s}) = c.$$
\end{proposition}

\begin{proof}
  For any $(x,s,y) \in \Pcal^0 \times \Dcal^0$, $Ax = b$ and $A^{\top} y  + s = c$ hold. Therefore, 
  $$A(x + \alpha \overbar{\Delta x}) = Ax + \alpha A \overbar{\Delta x} = b + \alpha A \Bcal_{\Ncal} \Delta z = b, $$
 and similarly,
\begin{align*}
A^{\top} (y + \alpha \overbar{\Delta y}) + (s + \alpha \overbar{\Delta s}) =  \left[ A^{\top}y + s \right] + \alpha \left[ A^{\top} \overbar{\Delta y} + \overbar{\Delta s} \right]  &=  \left[ A^{\top}y + s \right] + \alpha \left[ A^{\top} \overbar{\Delta y} + (- \Bcal_{\Rcal} \overbar{\Delta y}) \right] \\
&= c + \alpha \left[ A^{\top} \overbar{\Delta y} + (-  A^{\top} \overbar{\Delta y}) \right] = c.
\end{align*}
\end{proof}


\subsection{Scaling, eigenvalues and neighborhoods of the central path}
From here, we follow Monteiro and Tsuchiya \cite{monteiro2000polynomial} and introduce a group of scaling automorphims which map the cone $\Kcal$ onto itself. We then use this group to characterize the scale-invariant neighborhoods of the central path. 

Let 
\begin{equation}\label{e7}
    \Gcal_i = \left\{ \lambda \wtT_i : \lambda > 0, \wtT_i \in \R{k_i \times k_i} , \wtT_i^{\top} J_{k_i} \wtT_i = J_{k_i}, (\wtT_i)_{00} > 0 \right\},
\end{equation}
where 
$$ J_{k_i} \equiv \begin{pmatrix}
1 & 0 \\
0 & -I
\end{pmatrix} \in \R{k_i \times k_i}.$$
It follows that $\Gcal_i$ is defined as the auto-morphism group of the cone $\Kcal_i$; the set of all nonsingular matrices $T_i$ satisfying $\Kcal_i = T_i (\Kcal_i) \equiv \left\{ T_i x_i : x_i \in \Kcal_i \right\}$.\footnote{A proof of this fact can be found in the appendix of \cite{monteiro2000polynomial}.} Likewise, choosing
$$ \Gcal \equiv \left\{ T = \diag (T_1, \dots, T_n) : T_i \in \Gcal_i, i \in [n] \right\},$$
we have that $\Gcal$ is a subgroup of the auto-morphism group of the cone $\Kcal.$

Each element of the Lie group $F \in \Gcal_i$ has a special structure which allows one to easily construct the matrix $F$ as well as its inverse; a fact that will be very useful later in our complexity analysis. The following result from \cite{tsuchiya1999convergence} formalizes this fact. 
\begin{proposition}[Proposition 2.1 \cite{tsuchiya1999convergence}]\label{prop:tscuchiya-F}
Let $F$ be a symmetric positive definite element of $\Gcal_i$. Then, $F$ is written as 
$$F =  \begin{pmatrix}
    u & v^{\top} \\
    v & I + \frac{v v^{\top}}{1 + u}
     \end{pmatrix}, \quad u^2 - v^{\top} v = 1, \quad u > 0,\quad v \in \R{k_i - 1}.$$
Furthermore, the inverse of $F$ is 
$$F^{-1} =  \begin{pmatrix}
 u & -v^{\top} \\
    -v & I + \frac{v v^{\top}}{1 + u}
     \end{pmatrix},$$
obtained by just reversing the off-diagonal part of $F$. 
\end{proposition}
The next result from \cite{monteiro2000polynomial} is adapted from Proposition 2.1 of \cite{tsuchiya1999convergence}, and provides an explicit definition of the unique $\Gcal \succ 0$ that maps $e$ to $x$. 
\begin{proposition}[Proposition 1 \cite{monteiro2000polynomial}]\label{prop1}
 For any $x \in \interior{(\Kcal)}$, there exists a unique symmetric matrix in $\Gcal$ which maps $e$ to $x$ given by $T_x \equiv \diag (T_{x_1}, \dots, T_{x_n})$ where for all $i \in [n]$, 
 \begin{equation}\label{e8}
     T_{x_i} = \begin{pmatrix}
     x_{i0} & x_{i1}^{\top} \\
     x_{i1} & \beta_{x_i} I + \dfrac{x_{i1} x_{i1}^{\top}}{\beta_{x_i} + x_{i0}}
     \end{pmatrix}, 
 \end{equation}
 and 
 \begin{equation}\label{e9}
     \beta_{x_i} = \sqrt{x_{i0}^2 - \| x_{i1} \|^2 }.
 \end{equation}
 Moreover, $T_x$ is positive definite. 
\end{proposition}

Following \cite{monteiro2000polynomial, tsuchiya1999convergence}, we define the set of $2n$ eigenvalues $\left\{ \lambda_i^j : i = 1, \dots, n, j = 0, 1 \right\}$ corresponding to $v = (v_1, \dots, v_n) \in \R{k_1} \times \cdots \times \R{k_n}$ of the Cartesian algebra to be
$$ \lambda_i^0 = \lambda_i^0 (v) \equiv v_{i0} - \| v_{i1} \|, ~~\lambda_i^1 = \lambda_i^1 (v) \equiv v_{i0} + \| v_{i1} \|,$$
for $i = 1, \dots, n$. Hence, we can conclude $v \in \Kcal$ if and only if $\lambda_i^0 \geq 0$ for all $i$ and similarly, that $v \in \interior{(\Kcal)}$ if and only if $\lambda_i^0 >  0$. For a more detailed explanation of eigenvalues in the context of SOCOPs, we refer the reader to Section 2.4 of \cite{tsuchiya1999convergence}. 

We now use these definitions to express the neighborhoods of the central path. For any $(x,s) \in \interior{(\Kcal)} \times \interior{(\Kcal)}$, we have the following distance metrics $d (x,s)$:
\begin{align*}
    d_2 (x,s) &\equiv \sqrt{ \sum_{i = 1, \dots, n, j = 0,1} \left( \lambda_i^j (w_{xs} - \mu \right)^2} = \sqrt{2} \| w_{xs} - \mu e \|. \\
    d_{\infty} (x,s) &\equiv \max_{\substack{i = 1, \dots, n, \\j = 0,1}} \left| \lambda_i^j (w_{xs} ) - \mu \right| = \max_{i = 1,  n} \left\{ \left| w_{i0}  + \|w_{i1}\| - \mu \right|,\left| w_{i0} - \|w_{i1}\|, - \mu \right|  \right\},
\end{align*}
where $\mu = \mu(x,s)$ and 
\begin{equation}\label{e:10}
    w_{xs} = (w_1, \dots, w_n) \equiv T_x s.
\end{equation}
Then, for $\gamma \in (0,1)$, the short-step (or Euclidean), and infinity neighborhoods of the central path are respectively given by
\begin{align*}
    \Ncal_2 (\gamma) &= \left\{ (x,s,y) \in \Pcal^0 \times \Dcal^0 : d_2 (x,s) \leq \gamma \mu (x,s) \right\}, \\
    \Ncal_{\infty} (\gamma) &= \left\{ (x,s,y) \in \Pcal^0 \times \Dcal^0 : d_{\infty} (x,s) \leq \gamma \mu (x,s) \right\}.
\end{align*}

One can observe that $d_{\infty} (x,s) \leq d_2 (x,s)$ for all $(x,s) \in \interior{(\Kcal)} \times \interior{(\Kcal)}$, and therefore $\Ncal_2 (\gamma) \subset \Ncal_{\infty} (\gamma)$ \cite{monteiro2000polynomial}. We point out that the product $w_{xs} = T_x s$ is the SOCO analog of the quantity $X^{1/2} S X^{1/2}$ that arises in the context of SDO. This quantity constitutes the scaled dual variable when the primal variable $X$ is scaled to the identity matrix $I$. For our purposes, $w_{xs} = T_x s$ is the scaled dual variable when we scale $x$ to $e$, which is why we replace the distance measure $\| X^{1/2} S X^{1/2} - \mu I\|_F$ that arises in the context of SDO with $\sqrt{2} \| w_{xs} - \mu e \|$.

The following result from \cite{tsuchiya1999convergence} establishes the invariance properties of the eigenvalues of $w_{xs}$. 

\begin{proposition}[Proposition 2.4 in \cite{tsuchiya1999convergence}]\label{prop2}
 Suppose that $(x,s) \in \interior{(\Kcal)} \times \interior{(\Kcal)}$ and $G \in \Gcal$. Let $(\wtx, \wts) \equiv (G^{\top} x, G^{-1} s)$, $w \equiv w_{xs}$ and $\wtw = w_{\wtx \wts}$. Then:
 \begin{itemize}
     \item[(a)] $\wtw_{i0} = w_{i0}$ and $\| \wtw_{i1} \| = \|w_{i1} \|$ for every $i = 1, \dots, n$;
     \item[(b)] $\lambda_i^j (\wtw) = \lambda_i^j (w)$ for every $i = 1, \dots, n$ and $j = 0,1$;
     \item[(c)] $d_2 (\wtx, \wts) = d_2 (x, s)$ and $d_{\infty} (\wtx, \wts) = d_{\infty} (x, s)$.
 \end{itemize}
\end{proposition}

\section{Technical Results}\label{s:tech}
In this section, we establish results that are necessary for proving polynomial convergence of the IF-QIPM for SOCOPs. The results are adapted from \cite{monteiro1999polynomial} to account for the inexactness in our solution to the complementarity equation. We first prove that the AHO direction \eqref{e6} is well defined in the neighborhood $\Ncal_{\infty}$ for $\gamma \in (0, 1/3)$, regarldess of errors introduced to the complementarity of the solution by quantum tomography. We then show that each member of the Monterio-Zhang (MZ) family of directions for SDO in the context of SOCO reduces to the AHO direction in the scaled space. In this manner, our results for the AHO direction extend to each member of the MZ family of directions. 

Given $(x,s) \in \interior{(\Kcal)} \times \interior{(\Kcal)}$, we follow \cite{monteiro2000polynomial} in defining the quantities
\begin{subequations}
\begin{align}
    X &\equiv \mat (x), \nonumber \\
    S &\equiv \mat (s), \nonumber \\
    R_{xs} &\equiv T_x X^{-1} ST_x,  \label{e11}\\
    W_{xs} &\equiv \mat (w_{xs}). \label{e12}
\end{align}
\end{subequations}
Further, note that the triple $(x, s, y)$ is the solution which serves as the classical counterpart to the solution of our quantum Newton linear system $| z, y \rangle$. In particular, $(x, s, y)$ solves the system
\begin{subequations}\label{e6}
\begin{align} 
S \Delta x + X \Delta s &= \sigma \mu e - Xs + r \label{e6a} \\
A^{\top} \Delta y + \Delta s &= 0 \label{e6b}\\
A \Delta x &= 0 \label{e6c},
\end{align}
\end{subequations}
where $r$ is a residual term which captures the errors introduced by our use of inexact tomography. 
We assume that the residual $r$ satisfies
\begin{equation}\label{e:ra1}
\|r\|\leq \eta\|\sigma\mu e-Xs\|,
\qquad
\|r\|\leq \frac{\eta\gamma\sigma\mu}{\sqrt{2}},
\tag{AR1}
\end{equation}
where $\eta\in(0,1)$.

\begin{lemma}[Lemma 1 in \cite{monteiro2000polynomial}] \label{lem1}
For any $x \in \interior{(\Kcal)}$, the matrices $X$ and $T_x$ satisfy:
\begin{itemize}
    \item[(a)] $X - T_x = U_x = \diag (U_{x_i} : i = 1, \dots, n)$, where 
    $$ U_{x_i} = \begin{bmatrix}
        0 & 0 \\
        0 & (x_{i0} - \beta_{x_i}) P_{x_i}     \end{bmatrix}$$
        and $P_{x_i}$ is the orthogonal projection matrix onto the subspace orthogonal to $x_{il}$, namely
        \begin{equation}\label{e13}
            P_{x_i} \equiv I - \frac{x_{i1} x_{i1}}{\| x_{i1} \|^2}
        \end{equation}
    \item[(b)] $T_x X^{-1} = X^{-1} T_x = \diag (I - x_{i0}^{-1} U_{x_i} : i = 1, \dots, n)$; as a consequence $T_x X^{-1} e = e;$
    \item[(c)] $X$ and $T_x$ commute and $X \succeq T_x$. 
\end{itemize}
\end{lemma}


The following two lemmas from \cite{monteiro2000polynomial} play a crucial role in the analysis of our algorithm. 

\begin{lemma}[Lemma 2 in \cite{monteiro2000polynomial}]\label{lem2}
We have $R_{xs} = \diag (R_i:i = 1, \dots, n)$, where
\begin{equation}\label{e14}
    R_{i} = \begin{bmatrix}
        w_{i0} & w_{i1}^{\top} \\
        w_{i1} & \wtR_i
    \end{bmatrix}
\end{equation}
with $(w_{i0}, w_{i1}) = T_{x_i} s_i \in \R{} \times \R{k_i - 1}$ and 
\begin{equation}\label{e15}
    \wtR_i \equiv \frac{1}{x_{i0}} \left[ w_{i1} x_{i1}^{\top} + \beta_{x_i}^2 s_{i0} I \right] = \frac{w_{i1} x_{i1}^{\top}}{x_{i0}} + \left( w_{i0} -  \frac{w_{i1}^{\top} x_{i1}}{x_{i0}}\right) I.
\end{equation}
\end{lemma}

\begin{lemma}[Lemma 3 in \cite{monteiro2000polynomial}]\label{lem3}
Let $(x,s,y) \in \interior{(\Kcal)} \times \interior{(\Kcal)} \times \R{m}$ be a triple such that 
$$ \max_{i,j} \left| \lambda_i^j (w_{xs}) - v \right| \leq \gamma \nu,$$
for some scalars $\gamma > 0$ and $\nu > 0$. Then, 
\begin{subequations}
\begin{align}
    \| R_{xs} - W_{xs} \| &\leq 2 \gamma \nu \label{e20}, \\
    \| W_{xs} - \nu I  \| &\leq \gamma \nu. \label{e21}
\end{align}
As a consequence,
$$  \| R_{xs} - \nu I \| \leq 3 \gamma \nu.$$
\end{subequations}
\end{lemma}

The next two results from \cite{monteiro2000polynomial} certify that the AHO direction is well defined for points in the neighborhood $\Ncal_{\infty} (\gamma)$ with $\gamma \in (0, 1/3)$.
\begin{lemma}[Lemma 4 in \cite{monteiro2000polynomial}] \label{lem4}
Let $(x,s,y) \in \interior{(\Kcal)} \times \interior{(\Kcal)} \times \R{m}$ be a triple such that 
\begin{equation}\label{e22}
    \| R_{xs} - \nu I \| \leq \tau \nu,
\end{equation}
for some scalars $\tau \in (0,1)$ and $\nu > 0$. Assume that $(u,v) \in \R{K} \times \R{K}$ and $h \in \R{K}$ satisfy 
\begin{equation}\label{e23}
    Su + Xv = h,~~u^Tv \geq 0,
\end{equation}
and define $\delta_u \equiv \| T_x^{-1} u \|$ and $\delta_v \equiv \| T_x v \|$. Then, 
\begin{equation}\label{e24}
    \delta_u \leq \frac{\| T_x X^{-1} h \|}{(1-\tau) \nu},~~\delta_v \leq \frac{2 \| T_x X^{-1} h \|}{1 - \tau}. 
\end{equation}
\end{lemma}

\begin{theorem}[Theorem 1 in \cite{monteiro2000polynomial}]\label{t:thrm1Monteiro}
Let $(x,s,y) \in \interior{(\Kcal)} \times \interior{(\Kcal)} \times \R{m}$ be a point such that
$$ \max_{i,j} \left| \lambda_i^j (w_{xs}) - v \right| \leq \gamma \nu,$$
for some scalars $\gamma \in (0, 1/3)$ and $\nu > 0$. Then, the system \eqref{e6} has a unique solution. In particular, the AHO direction is well-defined at every point $(x,s,y) \in \interior{(\Kcal)} \times \interior{(\Kcal)} \times \R{m}$ such that $d_{\infty} (x,s) < \mu(x,s)/3$. 
\end{theorem}

Next we establish the validity of using a classical estimate of the solution to our quantum solution to obtain a classical solution to the system \eqref{e6}, and show that this solution is unique. 

\begin{theorem}\label{lemmaQuantClass}
Let $(x,s,y) \in \interior{(\Kcal)} \times \interior{(\Kcal)} \times \R{m}$ and $(\Delta z, \Delta y)$ be a classical estimate of the solution to the quantum Newton linear system \eqref{e:NewtonQ} after using tomography. Then, 
$$ (\Delta x , \Delta s , \Delta y) = \left( \Bcal_{\Ncal} \Delta z, - A^{\top} y, \Delta y \right)$$
is a solution to the classical Newton linear system \eqref{e6}. Moreover, if the system \eqref{e6} has a unique solution, then the quantum Newton linear system \eqref{e:NewtonQ} has a unique solution. 
\end{theorem}

\begin{proof}
As in \cite{augustino2021quantum}, the first part of the statement can be verified trivially via substitution. Uniqueness follows from a simple proof by contradiction. Suppose, in order to arrive at a contradiction, that that the system \eqref{e:NewtonQ} has two distinct solutions. Then, \eqref{e6} cannot have a unique solution, as $\Delta x$ and $\Delta s$ are uniquely defined as linear combinations of basis elements. 
\end{proof}


For our work here, we define
\begin{align*}
    x(\alpha) &\equiv x + \alpha \Delta x, 
    &s(\alpha) &\equiv s + \alpha \Delta s, \\
    y(\alpha) &\equiv y + \alpha \Delta y, 
    &\mu (\alpha) &\equiv \frac{x(\alpha)^{\top} s(\alpha)}{n}.
\end{align*}
In the lemmas that follow, we seek to provide a bound on 
$$ \sqrt{2} \left\| T_x^{-1} x(\alpha) \circ T_x s(\alpha) - \mu (\alpha) e \right\|,$$
which majorizes our centrality measure $d_2 \left(x(\alpha),s(\alpha)\right).$ We make one additional assumption; that the residual term $r$ satisfies
\begin{equation} \label{e:ra2}
    \| T_x X^{-1} r \| \leq \eta \|  T_x X^{-1} (\sigma \mu e - Xs) \|. \tag{AR2}
\end{equation}

\begin{lemma}
Let $(x,s,y) \in \Pcal^0 \times \Dcal^0$ and let $(\Delta x, \Delta s,\Delta y)$ be a solution to the system \eqref{e6} for some $\sigma \in \R{}$. Then for every $\alpha \in \R{}$ we have: 
\begin{subequations} 
\begin{align}
    \mu (\alpha) &= (1 - \alpha + \sigma \alpha) \mu + \alpha \frac{e^{\top} r}{n}, \label{e26} \\
    T_x^{-1} x(\alpha) \circ T_x s(\alpha) - \mu (\alpha) e &=(1-\alpha) (w_{xs} - \mu e) + \alpha (W_{xs} - R_{xs}) \wtDx ] \nonumber \\  &~~~~+ \alpha \left[ T_x X^{-1} r - \frac{e^{\top} r}{n}e \right] +
    \alpha^2 \wtDx \circ \wtDs, \label{e27}
\end{align}
\end{subequations}
where $\mu = \mu (x,s)$ and 
\begin{equation}\label{e28}
    \wtDx \equiv T_x^{-1} \Delta x, ~~~~ \wtDs \equiv T_x \Delta s. 
\end{equation}
\end{lemma}

\begin{proof}
Since $(x,s,y) \in \Pcal^0 \times \Dcal^0$ by assumption, applying \eqref{e6b} and \eqref{e6c}, one has $\Delta x^{\top} \Delta s = 0.$ Next, multiplying \eqref{e6a} on the left by $e^{\top}$ yields 
$$
    e^{\top} S \Delta x + e^{\top} X \Delta s =  s^{\top} \Delta x + x^{\top} \Delta s = \sigma n \mu - x^{\top} s + e^{\top} r 
    = - (1-\sigma) n \mu + e^{\top} r.
$$
Hence, 
\begin{align*}
    x(\alpha)^{\top} s(\alpha) &= \left(  x + \alpha \Delta x \right)^{\top} \left( s + \alpha \Delta s \right) 
    = x^{\top} s + \alpha \left( s^{\top} \Delta x + x^{\top} \Delta s \right) \\
    &= n \mu + \alpha[- (1-\sigma) n \mu + e^{\top} r] 
    = n \mu \left[ 1 - \alpha(1-\sigma)\right] + \alpha e^{\top} r.
\end{align*}
Thus, \eqref{e26} follows from dividing both sides of this equality by $n$. 
On the other hand, multiplying \eqref{e6a} on the left by $T_{x} X^{-1}$, as well as applying \eqref{e:10}, \eqref{e11}, \eqref{e28}
 and Lemma \ref{lem1}(b), yields
\begin{align*}
     \wtDs = T_x \Delta s = T_x X^{-1} \left( \sigma \mu e  - Xs + r - S \Delta x\right) = \sigma \mu e - w_{xs} + T_x X^{-1} r - R_{xs} \wtDx. 
\end{align*}
We then apply this relation, along with \eqref{e:10}, \eqref{e12}, \eqref{e28} and the fact that $u \circ v = \mat (u) v$ for all $u,v \in \R{K}$, from which it follows
\begin{align*}
     T_x^{-1} x(\alpha) &\circ T_x s(\alpha) = T_x^{-1}\left(  x + \alpha \Delta x \right) \circ T_x \left( s + \alpha \Delta s \right)  \\
     &= \left(  e + \alpha \wtDx \right) \circ  \left( w_{xs} + \alpha \wtDs \right) \\
     &= w_{xs}  + \alpha \left(w_{xs} \circ \wtDx + \wtDs \right) + \alpha^2 \wtDx \circ \wtDs \\
     &= w_{xs}  + \alpha \left[\sigma \mu e - w_{xs} + T_x X^{-1} r + (W_{xs} - R_{xs}) \wtDx \right] + \alpha^2 \wtDx \circ \wtDs.
\end{align*}
Combining the above result with \eqref{e26} yields \eqref{e27} and the proof is complete. 
\end{proof}

The following lemma establishes bounds on the norms involving the residual terms that appear in the rest of our analysis. 

\begin{lemma}
Let $r$ be a residual term satisfying the assumptions \eqref{e:ra1}-\eqref{e:ra2}. Then, 
\begin{subequations}
\begin{align}
   \sqrt{2} \left\| T_x X^{-1} r \right\| &\leq \eta \gamma \sigma \mu \label{e:rBound}\\
   \sqrt{2} \left\| T_x X^{-1} r - \frac{e^{\top} r}{n} e \right\| &\leq  \eta \gamma \sigma \mu. \label{e:RinnerBound}
\end{align}
\end{subequations}
\end{lemma}

\begin{proof}
Recall from from Lemma \ref{lem1}(b) that $T_x X^{-1} e = e$. By our assumption \eqref{e:ra2} we have:
$$\left\| T_x X^{-1} r \right\| \leq \eta \left\| T_x X^{-1} (\sigma \mu e - Xs) \right\| = \eta \left\| (\sigma \mu e - w_{xs}) \right\| \leq \eta \gamma \sigma \mu/\sqrt{2}.$$
and therefore \eqref{e:rBound} holds.

For ease of notation, we define $\wtr \equiv T_x X^{-1} r$. Then, expanding the square and using the fact that $e^{\top} e = n$ along with $T_x X^{-1} e = e$, we observe
\begin{align*}
    \left\|\wtr - \frac{e^{\top} r}{n} e \right\|^2 &=  \left( \wtr - \frac{e^{\top} r}{n} e \right)^{\top} \left( \wtr - \frac{e^{\top} r}{n} e \right) \\
    &= \| \wtr \|^2 - \frac{2}{n} r^{\top} \left( T_x X^{-1} \right)^{\top} \left( e^{\top} r e \right) + \frac{1}{n} (e^{\top} r)^2 \\
     &= \| \wtr \|^2 - \frac{2}{n} r^{\top} T_x X^{-1} \left( e^{\top} r e \right) + \frac{1}{n} (e^{\top} r)^2 \\
    &= \| \wtr \|^2 - \frac{2}{n} r^{\top} \underbrace{(T_x X^{-1} e)}_{=~e} r^{\top} e + \frac{1}{n} (e^{\top} r)^2 \\
     &= \| \wtr \|^2 - \underbrace{\frac{1}{n} (e^{\top} r)^2}_{\geq ~0} \leq \| \wtr \|^2. 
\end{align*}
That is, \eqref{e:RinnerBound} holds. 
\end{proof}

The following result provides bounds on the norms of the scaled search directions $\| \wtDx \|$ and $\| \wtDs \|$ that account for the inexactness in solving the complementarity equation, and therefore corresponds to the inexact analogue of Lemma 6 in \cite{monteiro2000polynomial}. 

\begin{lemma}\label{l:solSize}
Suppose that $(x,s,y) \in \Ncal_2 (\gamma)$ for some constant $\gamma \in (0,1/3)$ and let $(\Delta x , \Delta s, \Delta y)$ be the unique solution of the system \eqref{e6}, which is a classical estimate of the solution to the quantum Newton linear system \eqref{e:NewtonQ}. Then, the directions $\wtDx$ and $\wtDs$ as defined in \eqref{e28} satisfy:
\begin{equation}\label{e29}
    \left\| \wtDx \right\| \leq \frac{(1+\eta) \Theta}{2},~~~\left\| \wtDs \right\| \leq (1+\eta) \Theta \mu,
\end{equation}
where $\eta \in (0,1)$, $\mu \equiv \mu (x,s)$ and 
$$ \Theta = \frac{2 \left[\gamma^2 /2 + (1-\sigma)^2 n \right]^{1/2} }{1 - 3 \gamma}.$$
\end{lemma}

\begin{proof}
First we note that $w^{\top}_{xs} e = s^{\top} T_x e = s^{\top} x = n \mu$
and $\|w_{xs} - \mu e \| \leq \gamma \mu/\sqrt{2}.$ Hence,
\begin{align}
    \|w_{xs} - \sigma \mu e \|^2 &= \|w_{xs} -  \mu e \|^2  + \|\mu e - \sigma \mu e \|^2 + 2 (1-\sigma) \mu (w_{xs} - \mu e)^{\top} e \nonumber \\ &\leq \left[ \frac{\gamma^2}{2} + (1-\sigma)^2 n \right] \mu^2.  \label{e30}
\end{align}
Due to the fact that $d_{\infty} (x,s) \leq d_2 (x,s) \leq \gamma \mu$, applying Lemma \ref{lem3} with $\nu = \mu$ one can observe that \eqref{e22} holds for $\tau = 3\gamma < 1$, and $\nu = \mu$.  

Thus, we apply \eqref{e:10}, \eqref{e30}, Lemma \ref{lem1}(b) and Lemma \ref{lem4} with $\nu = \mu$, $(u,v) = (\Delta x, \Delta s)$, $h = \sigma \mu e - Xs + r$ and $\tau = 3 \gamma$ such that 
\begin{align*}
    \left\| \wtDx \right\| &\leq \frac{\left\| T_x X^{-1} (\sigma \mu e - Xs + r) \right\|\mu^{-1}}{1- 3\gamma} \leq \frac{\left( \left\| T_x X^{-1} (\sigma \mu e - Xs) \right\| +  \left\|T_x X^{-1} r \right\|\right) \mu^{-1} }{1- 3\gamma}\\ &\leq \frac{(1+\eta)\left\| T_x X^{-1} (\sigma \mu e - Xs ) \right\| \mu^{-1} }{1- 3\gamma} = \frac{(1+\eta) \Theta}{2}, \\
   \left\| \wtDs\right\| &\leq \frac{2 \left\| T_x X^{-1} (\sigma \mu e - Xs + r) \right\|}{1- 3\gamma} \leq \frac{2 \left(\left\| T_x X^{-1} (\sigma \mu e - Xs) \right\| +  \left\|T_x X^{-1} r \right\| \right)}{1- 3\gamma} \\ &\leq \frac{2 (1+\eta)\left\| T_x X^{-1} (\sigma \mu e - Xs ) \right\|}{1- 3\gamma} = (1+\eta) \Theta \mu.
\end{align*}
\end{proof}



\begin{lemma}[Lemma 7 in \cite{monteiro2000polynomial}]\label{lem7}
Let $u_i, v_i \in \R{k_i}$ for $i = 1, \dots, n$ and define $u \equiv (u_1, \dots, u_n)$ and $v \equiv (v_1, \dots, v_n)$. Then,
$$ \| u \circ v \| \leq \sqrt{2} \|u \| \| v\|.$$
\end{lemma}


In the next result, we establish an upper bound on a quantity which majorizes our distance metric $d_2 (x(\alpha),s(\alpha))$. This result can be viewed as the inexact analogue of Lemma 8 from \cite{monteiro2000polynomial}.

\begin{lemma}\label{lem8}
 Suppose that $(x,s,y) \in \Ncal_2 (\gamma)$ for some constant $\gamma \in (0,1/3)$ and let $(\Delta x , \Delta s, \Delta y)$ be the unique solution of the system \eqref{e6} for some $\sigma \in \R{}$. Further, $(\Delta x , \Delta s, \Delta y)$ is a classical estimate of the solution $(\Delta z, \Delta y)$ to the quantum Newton linear system \eqref{e:NewtonQ}. Then, for any $\alpha \in [0,1]$ we have
 \begin{align}\label{e:31}
      \sqrt{2} &\left\| T_x^{-1} x(\alpha) \circ T_x s(\alpha) - \mu (\alpha) e \right\| \nonumber \\
      &\leq~~~~ \left[(1-\alpha)\gamma  + \sqrt{2} \alpha \gamma (1+\eta) \Theta  +  \alpha^2  (1+ 3 \eta) \Theta^2   + \alpha \eta \gamma \right] \mu. 
 \end{align}
\end{lemma}
 
 \begin{proof}
 Noting the fact that $d_{\infty} (x,s) \leq d_2 (x,s)$, it follows that the assumption made in Lemma \ref{lem3} holds with $\nu = \mu$. We therefore can apply \eqref{e20} with $\nu = \mu$, \eqref{e27}, \eqref{e29} and Lemma \ref{lem7}, which for all $\alpha \in [0,1]$ yields:
 \begin{align*}
     &\left\| T_x^{-1} x(\alpha) \circ T_x s(\alpha) - \mu (\alpha) e \right\|  \\
     &~~~~=  \sqrt{2}  \left\| (1-\alpha) (w_{xs} - \mu e) + \alpha (W_{xs} - R_{xs}) \wtDx  + \alpha \left[ T_x X^{-1} r - \frac{e^{\top} r}{n}e \right] \right\| \\
    &~~~~\leq (1-\alpha) \sqrt{2} \| w_{xs} - \mu e \| + \alpha \sqrt{2} \left\| R_{xs} - W_{xs} \right\| \| \wtDx \| + \alpha^2 \sqrt{2} \| \wtDx \circ \wtDs \| \\
    &~~~~~~~~~~~~+ \alpha \sqrt{2} \left\| T_x X^{-1} r - \frac{e^{\top} r}{n}e\right\| \\
    &~~~~\leq (1-\alpha) \sqrt{2} \| w_{xs} - \mu e \| + \alpha \sqrt{2} \left\| R_{xs} - W_{xs} \right\| \| \wtDx \| + \alpha^2 \sqrt{2} \| \wtDx \circ \wtDs \| \\
    &~~~~~~~~~~~~+\alpha \sqrt{2} \left\| T_x X^{-1} r\right\| \\
    &~~~~\leq (1-\alpha)\gamma \mu + \sqrt{2} \alpha \gamma (1+\eta) \Theta \mu + 2 \alpha^2 \| \wtDx \| \| \wtDs \| + \alpha\eta \gamma \mu \\
    &~~~~\leq (1-\alpha)\gamma \mu + \sqrt{2} \alpha \gamma (1+\eta) \Theta \mu + 2 \alpha^2 \left[\frac{1}{2} (1+\eta) \Theta \right][(1+\eta) \Theta \mu] + \alpha\eta \gamma \mu \\
    &~~~~= (1-\alpha)\gamma \mu + \sqrt{2} \alpha \gamma (1+\eta) \Theta \mu +  \alpha^2  (1+\eta)^2 \Theta^2  \mu + \alpha\eta \gamma \mu \\
    &~~~~= (1-\alpha)\gamma \mu + \sqrt{2} \alpha \gamma (1+\eta) \Theta \mu +  \alpha^2  (1+ 2\eta + \eta^2) \Theta^2  \mu + \alpha \eta \gamma \mu \\
     &~~~~\leq (1-\alpha)\gamma \mu + \sqrt{2} \alpha \gamma (1+\eta) \Theta \mu +  \alpha^2  (1+ 3 \eta) \Theta^2  \mu + \alpha \eta \gamma \mu \\
     &~~~~=\left[(1-\alpha)\gamma  + \sqrt{2} \alpha \gamma (1+\eta) \Theta  +  \alpha^2  (1+ 3 \eta) \Theta^2   + \alpha \eta \gamma \right] \mu,
 \end{align*}
 where the final inequality follows from the fact that $\eta^2 < \eta$ as $\eta \in (0,1)$. 
 \end{proof}

We are now able to state the following lemma from \cite{monteiro2000polynomial}, which shows that the left hand side of \eqref{e:31} majorizes $d(x(\alpha), s(\alpha))$. 

\begin{lemma}[Lemma 9 in \cite{monteiro2000polynomial}]\label{lem9}
Suppose $(x,s) \in \interior{(\Kcal)} \times \interior{(\Kcal)}$ and let $\mu = \mu (x,s)$. Then, 
$$d_2 (x,s) \equiv \sqrt{2} \left\| w_{xs} - \mu \right\| = \min_{G \in \Gcal} \left\| x_G \circ s_G - \mu e \right\|,$$
where $x_G \equiv G^{\top} x$ and $s_G \equiv G^{-1} s$ for every $G \in \Gcal$.
\end{lemma} 

\begin{proof}
The result follows directly from Lemma 2.10 in \cite{tsuchiya1999convergence}, and is provided in full detail in \cite{monteiro2000polynomial}.
\end{proof}

In the final lemma of this section, we provide a result which serves to establish the feasibility of the sequence of iterates. 

\begin{lemma}[Lemma 10 in \cite{monteiro2000polynomial}]\label{lem10}
Let $(x,s) \in \Kcal \times \Kcal$ be given. If $x \circ s \in \interior{(\Kcal)}$, then $(x,s) \in \interior{(\Kcal)} \times \interior{(\Kcal)}$. In particular, if $\sqrt{2} \| x \circ s - \nu e \| \leq \gamma \nu$ for some $\gamma \in (0,1)$ and $\nu > 0$, then $(x,s) \in \interior{(\Kcal)} \times \interior{(\Kcal)}$.
\end{lemma}

\subsection{The MZ family of directions}
In this section we discuss the MZ family directions for SOCOPs. Given that these directions arise as a natural extension of the Monteiro and Zhang family of directions for SDOPs, this family also emerges from computing the AHO direction \eqref{e6} associated with a scaled problem, and subsequently mapping the resulting direction to the original (unscaled) space. 

In particular, for a given matrix $G \in \Gcal$, we consider the change of variables
\begin{equation}\label{e37}
    \wtx \equiv G^{\top} x,\quad (\wts, \wty) \equiv \left( G^{-1} s, y \right).
\end{equation}
Upon scaling the data:
$$ \widetilde{c} \equiv G^{-1}c, \quad \widetilde{A} \equiv A G^{-\top}, \quad \widetilde{b} = b,$$
one can observe that the primal and dual SOCOPs \eqref{e:SOCO} and \eqref{e:SOCOD} can be rewritten according to this scaling as:
\begin{align}
    (\widetilde{P})&\min \left\{ \tilde{c}^{\top}\tilde{x}: \widetilde{A} \tilde{x} = \tilde{b},~\tilde{x}\in \Kcal \right\},  \label{e:scaledP}\\
    (\widetilde{D})&\max \left\{ \tilde{b}^{\top} \tilde{y} : \widetilde{A}^{\top} \tilde{y} + \tilde{s} = \tilde{c},~\tilde{s} \in \Kcal\right\}.  \label{e:scaledD}
\end{align}
Now, one can observe that by Proposition \ref{prop2}, along with the relation $\mu(x,s) = \mu (\tilde{x}, \tilde{s})$, it follows
$$
     (\tilde{x}, \tilde{s}, \tilde{y}) \in \widetilde{\Ncal}_2 (\gamma) ~\iff (x,s,y) \in \Ncal_2 (\gamma), \quad
     (\tilde{x}, \tilde{s}, \tilde{y}) \in \widetilde{\Ncal}_{\infty} (\gamma) \iff (x,s,y) \in \Ncal_{\infty} (\gamma),
$$
where $\widetilde{\Ncal}_2$ and $\widetilde{\Ncal}_{\infty}$ denote the 2-norm and $\infty$-norm neighborhoods of the central path for the scaled primal-dual SOCO pair \eqref{e:scaledP}-\eqref{e:scaledD}. Further, for $\nu > 0$ denote a point on the central path of \eqref{e:scaledP}-\eqref{e:scaledD} by $(\tilde{x}_{\nu}, \tilde{s}_{\nu}, \tilde{y}_{\nu})$ where $(\tilde{x}_{\nu}, \tilde{s}_{\nu}, \tilde{y}_{\nu}) = (G x_{\nu}, G^{-1} s_{\nu}, y_{\nu})$. 

Now to see how $G \in \Gcal$ induces scaled Newton direction, note that a strictly feasible point $(x,s,y) \in \Pcal^0 \times \Dcal^0$ maps to an interior feasible point $(\tilde{x}, \tilde{s}, \tilde{y})$ as given by \eqref{e37}. At this scaled point, $(\tilde{x}, \tilde{s}, \tilde{y})$ we computed the corresponding AHO direction $(\wtDx, \wtDs, \wtDy)$, which we can map back to the original space; providing either the AHO direction, or another direction from the MZ family with scaling $G$. Hence, 
$$ (\Delta x, \Delta s, \Delta y) = (\Delta x_G, \Delta s_G, \Delta y_G)$$
where
$$ \Delta x = G^{-\top} \wtDx, ~~~(\Delta s, \Delta y) = (G \wtDs , \wtDy).$$
That is; $ (\Delta x, \Delta s, \Delta y) = (\Delta x_G, \Delta s_G, \Delta y_G)$ solves the system 
\begin{equation}\label{e6scaled}
    \widetilde{S} G^{\top} \Delta x + \widetilde{X} G^{-1} \Delta s = \sigma \mu e - \widetilde{X} \tilde{s} + r, \quad
A^{\top} \Delta y + \Delta s = 0, \quad
A \Delta x = 0,  
\end{equation}
with $\widetilde{X} = \mat (\tilde{x})$ and $\widetilde{S} = \mat (\tilde{s})$.
Then, for any member of the MZ family of directions for SOCO with associated scaling matrix $G$, we can write the scaled quantum Newton linear system as
\begin{equation}\label{e:NewtonQS}
\begin{bmatrix}
    \widetilde{S} G^{\top} \Bcal_{\Ncal} &-  \widetilde{X} G^{-1} A
\end{bmatrix}
\begin{bmatrix}
    \Delta z\\
    \Delta y
\end{bmatrix}
= \sigma \mu e - \widetilde{X}\wts  + r.
\end{equation}

Now, the choice of $G$ determines the scaled AHO direction $(\Delta x_G, \Delta s_G, \Delta y_G)$ at the point $(\Delta x, \Delta s, \Delta y)$. As such, there are many possible choices of $G$, each endowed with its own properties. For example, setting $G = I$ yields the AHO direction, whereas $G = T_s$ yields the HKM direction, and $G = T_x^{-1}$ for the dual counterpart of the HKM direction. Further, the MZ family of directions includes the Nesterov-Todd (NT) direction $G = G_{xs}$, where $G_{xs}$ is the unique positive semidefinite matrix satisfying $G^2 x = s$. 

Therefore, all of the results presented in this section for the unscaled AHO direction apply to every direction in the MZ family of directions, as we have demonstrated that every such direction reduces to the AHO direction in the scaled space, along with the fact that the centrality measures and duality gap are scale invariant. These results are summarized in the following result from \cite{monteiro2000polynomial} and one additional result for the quantum Newton linear system.

\begin{corollary}[Corollary 2 in \cite{monteiro2000polynomial}]\label{c:cor2Monteiro}
Let $G \in \Gcal$ and $(x,s,y) \in \interior{(\Kcal)} \times \interior{(\Kcal)} \times \R{m}$ be a point such that
$$ \max_{i,j} \left| \lambda_i^j (w_{xs}) - v \right| \leq \gamma \nu,$$
for some scalars $\gamma \in (0, 1/3)$ and $\nu > 0$. Then, the system \eqref{e6scaled} has a unique solution.
\end{corollary}

\begin{corollary}
If the system \eqref{e6scaled} has a unique solution, then the quantum Newton linear system \eqref{e:NewtonQS} has a unique solution. 
\end{corollary}

\begin{proof}
The proof follows exactly from the proof of Theorem \ref{lemmaQuantClass}.
\end{proof}

Next, we will analyze the computational cost of classically preparing $G$, and its inverse $G^{-1}$ for the Nesterov-Todd and HKM directions. 

\subsubsection{Classical cost of scaling the problem}\label{ss:construct}
Following the discussion found in Section 3.2 of \cite{tsuchiya1999convergence}, consider the matrix 
$$ H_i (x_i, s_i) = \omega \begin{pmatrix} 
u & v^{\top} \\
v & I + \frac{vv^{\top}}{1 + u}
\end{pmatrix}
$$ 
where
\begin{align*}
    u &= \frac{\tau_0}{\beta_\tau}, \quad v = \frac{\tau_1}{\beta_\tau}, \\
    \tau &= (\tau_0, \tau_1) = (\bar{s}_0 + \bar{x}_0, \bar{s}_1 - \bar{x}_1), \\
    \bar{s} &= (\bar{s}_0, \bar{s}_1) = \omega^{-1} (s_{i0}, s_{i1}), \quad \bar{x} = (\bar{x}_0, \bar{x}_1) = \omega (x_{i0}, x_{i1}), \\
    \omega &= \left[ \frac{s_{i0}^2 - \| s_{i1}\|^2}{x_{i0}^2 - \| x_{i1}\|^2} \right]^{1/4},
\end{align*}
where $\beta_{\tau}$ is defined according to equation \eqref{e9}. It follows that $H_i \in \Gcal_i$ is the unique positive definite matrix\footnote{For a proof of this fact, and other properties of the NT scaling matrix for SOCOPs, we refer the reader to Section 7.3 in \cite{tsuchiya1999convergence}} satisfying 
$$ H_i^{-1} s = H^{\top}_i x.$$

If we scale the problem by $H = \textup{diag}(H_1, \dots, H_n)$, then we guarantee that the primal and dual variables scale to the same point, and in particular setting $G = H$ we obtain the Nesterov-Todd search direction. Now, it is easy to see that given $x$ and $s$, each $H_i$ can be constructed using $\Ocal(k_i)$ arithmetic operations for $i \in [n]$, and thus we can compute the Nesterov-Todd scaling matrix using $\Ocal(\sum_{i \in [n]} k_i) = \Ocal(K)$ arithmetic operations. Moreover, by Proposition \ref{prop:tscuchiya-F}, the inverse of the Nesterov-Todd scaling matrix can be computed with the same complexity, as the only difference between the two matrices is the sign of the off-diagonal elements. From the above, it is easy to discern that the HKM direction $G = T_s$ and its inverse can also be (classically) prepared in time $\Ocal(K)$. 

Next, letting $G = H$ and $G^{-1} = H^{-1}$, it can be easily checked (see, e.g., Section 3.3. in \cite{tsuchiya1999convergence}) that we can transform each block column $A_i$ of $A$ to $\tilde{A}_i$ using $\Ocal(k_i m)$ arithmetic operations for $i \in [n]$. Hence, hence transforming $A$ to $\tilde{A}$  
$$ \Ocal \left(\sum_{i \in [n]} k_i m \right)  = \Ocal(K m) = \Ocal (K^2)$$
arithmetic operations, as $m = \Ocal(K)$ by assumption. Likewise, using $G$ and $G^{-1}$ we can transform $c$, $x$ and $s$ to $\tilde{c}$, $\tilde{x}$ and $\tilde{s}$ using $\Ocal(\sum_{i \in [n]} k_i ) = \Ocal (K)$ arithmetic operations. We therefore conclude that given $x$ and $s$, the classical cost of constructing the scaling matrix $G$ (and its inverse), and subsequently scaling Newton system data is $\Ocal (K^2)$ in the worst case.

\section{Analysis of the Inexact-Feasible Quantum Interior Point Method for SOCOPs}\label{s:qipa} 
In this section, we present our Inexact-Feasible Quantum Interior Point Method for SOCOPs. We establish our algorithm's polynomial convergence, as well as results on implementing block encodings of the quantum Newton linear system, concluding with the overall running time of the SOCO-IF-QIPM. 

\subsection{A quantum interior point method for SOCOPs}\label{s:converge}
We quantize an IF-IPM for SOCO which is presented in Algorithm \ref{a:QIPM}. To initialize the algorithm, we calculate the bases $\Bcal_{\Ncal}$ and $\Bcal_{\Rcal}$ for the nullspace and rowspace of $A$, and store these matrices in QRAM. We can ignore the cost of this step as these operations need to be only carried out once, and as noted in Section \ref{ss:Nullspace}, one could equivalently recast the problem via the Self-Dual embedding model and trivially construct $\Bcal_{\Ncal}$ and $\Bcal_{\Rcal}$ via the coefficient matrix. Moreover, transforming the problem into its nullspace form is akin to the preprocessing steps (e.g., Cholesky factorization, ordering of the basis) that take place during the initialization phase of many optimization algorithms/solvers, both in theory and practice. 

Each iteration of our IF-QIPM proceeds as follows. In step \eqref{step:Compute}, we classically construct the scaling matrix $G$ associated with our choice of search direction, and its inverse $G^{-1}$. For our work, we choose the Nesterov-Todd scaling matrix, as it gives the strongest performance guarantees, and can be constructed in time that is negligible compared to other operations in each iteration; classically forming $G$ and $G^{-1}$ from $(x,s)$ only requires time $\Ocal (K)$. In step \ref{step:scale}, we scale the data $(A, b, c)$ to $(\tilde{A}, \tilde{b}, \tilde{c})$ and the current solution $(x, s, y)$ to $(\tilde{x}, \tilde{s}, \tilde{y})$. Following the discussion found in Section \ref{ss:construct}, we can scale the data using $\Ocal (K^2)$ arithmetic operations. 

In step \eqref{e:DirectionCompute} we construct and solve the scaled quantum Newton linear system \eqref{e:NewtonQS} via block encodings, and extract a classical estimate of the resulting quantum state using Algorithm \ref{a:iterative refinement for LS}. A detailed analysis for step \eqref{e:DirectionCompute} can be found in section \ref{ss:IR}, which can be accomplished in time $\tilde{\Ocal} \left(K \theta \kappa^2 + K^2\right)$. 

From here, we map our classical estimate $(\Delta z, \Delta y)$ of the solution to the quantum Newton linear system to $(\Delta x, \Delta s, \Delta y)$, which amounts to computing the matrix vector products $\Delta s = -A^{\top} \Delta y$ and $\Delta x = \Bcal_{\Ncal} \Delta z$  Finally, we classically  update the current solutions to the SOCOP $x$, $s$, and $y$, and the central path parameter $\mu$.

\begin{algorithm}[tb]
\textbf{Input:} Choose constants $\gamma \in (0,1/3)$ and $\delta \in (0,1)$ \\
Set $\sigma = 1 - \delta / \sqrt{2n}.$ \\
Let $\epsilon \in (0,1)$ and $(x^{(0)}, y^{(0)}, s^{(0)}) \in \Ncal_2 (\gamma)$ \\
Set $\mu_0 = \mu(x^{(0)}, s^{(0)})$.\\
Compute bases $\Bcal_{\Ncal}$ and $\Bcal_{\Rcal}$ of $\Ncal (A)$ and $\Rcal(A)$, and store these matrices in QRAM.\\
\textbf{while~}$\mu > \epsilon$:
    \begin{enumerate}
    \item $\mu = \mu(\alpha)$
        \item Classically construct the Nesterov-Todd scaling matrix $G$, and its inverse $G^{-1}$, store these matrices in QRAM \label{step:Compute}
        \item Scale $(A, b, c)$ to $(\tilde{A}, \tilde{b}, \tilde{c}) = (AG, b, G^{-1}c)$, and $(x, s, y)$ to $(\tilde{x}, \tilde{s}, \tilde{y}) = (G x, G^{-1} s, y)$, store in QRAM \label{step:scale}
        \item Use $(\tilde{x}, \tilde{s})$ to construct $(\widetilde{X}, \widetilde{S})$, store in QRAM
        \item Solve the quantum Newton linear system \eqref{e:NewtonQS} and extract estimate of solution using Algorithm \ref{a:iterative refinement for LS} \label{step:IR}
        \item Map classical estimate $(\Delta z , \Delta y)$ of $\left| \Delta z \circ \Delta y \right\rangle$ to $(\Delta x, \Delta s, \Delta y)$ according to \eqref{e:DirectionCompute}
        \item Update solution
        \begin{align*}
            x &\leftarrow x + \Delta x~y \leftarrow y + \Delta y ~\text{and}~s \leftarrow s + \Delta s\\
            k &\leftarrow k+1
        \end{align*}
    \end{enumerate}
 \caption{Short-step Quantum interior point method for SOCOPs}
 \label{a:QIPM}
\end{algorithm}


\subsection{Polynomial convergence}
In order to have a convergent algorithm, we need to ensure that the errors $\xi_k$ introduced from QLSA are properly chosen. Yet, by virtue of our use of the iterative refinement scheme in Algorithm \ref{a:iterative refinement for LS}, we can always choose $\xi_k = 10^{-2}$, a fact that yields significant improvements in performance. 

In the following result we procure the analysis of one iteration of the IF-QIPM for SOCOPs for chosen constants $\gamma$, $\delta$ and $\eta$. 

\begin{theorem}
Let $\gamma \in (0, 1/3)$, $\delta \in (0,1)$ and $\eta \in (0,1)$ be constants satisfying 
\begin{equation}\label{e35}
    (2+ 4\eta) \frac{2 (\gamma^2+ \delta^2)}{(1 - 3 \gamma)^2}  + \eta \gamma  \leq \left[ \left( 1 - \frac{\delta}{2n}\right)  -  \frac{\sqrt{2}}{\sqrt{n}} \eta \right] \gamma.
\end{equation}

Suppose that $(x,s,y) \in \Ncal_2 (\gamma)$ and let $(\Delta x, \Delta s, \Delta y)$ denote the solution to the system \eqref{e6} obtained from a classical estimate of the solution to our quantum Newton linear system \eqref{e:NewtonQ} with $\sigma \equiv 1 - \delta/\sqrt{2n}$. Then,
\begin{itemize}
    \item[(a)] $(\widehat{x}, \widehat{s}, \widehat{y}) \equiv (x + \Delta x, s + \Delta s, y + \Delta y) \in \Ncal_2 (\gamma)$
    
\item[(b)] The updated complementarity gap satisfies
\[
\left|\mu(\widehat{x},\widehat{s})-\sigma\mu(x,s)\right|
\leq \frac{\eta\gamma\sigma}{\sqrt{2n}}\mu(x,s).
\]
In particular, if $\delta>\eta\gamma$, then
\[
\mu(\widehat{x},\widehat{s})
\leq
\left(1-\frac{\delta-\eta\gamma}{\sqrt{2n}}\right)
\mu(x,s).
\]

\end{itemize}
\end{theorem}

\begin{proof}
In the following proof, we seek to establish that $$\left\| T_x^{-1} x(\alpha) \circ T_x s(\alpha) - \mu (\alpha) e \right\| \leq \gamma \mu (\alpha).$$
Given that we make no assumption regarding the sign of $r$, we can use the fact that $|e^{\top} r| \leq \| e\| \cdot \|r\| \leq \sqrt{2n} \eta \gamma \nu$ such that 
$$ \left| \frac{e^{\top} r}{n} \right| \leq \frac{\sqrt{2n}}{n} \eta \gamma \mu =  \frac{\sqrt{2}}{\sqrt{n}} \eta \gamma \mu.$$
Then, applying \eqref{e35}, Lemma \ref{lem8} and using the fact that $\Theta \geq \sqrt{2} \gamma$, for all $\alpha \in [0,1]$ we have
\begin{align*}
     \sqrt{2} \left\| T_x^{-1} x(\alpha) \circ T_x s(\alpha) - \mu (\alpha) e \right\| &\leq \left[(1-\alpha)\gamma  +  \alpha  (2+ 4\eta) \Theta^2   + \alpha \eta \gamma \right] \mu \\
     &= \left((1-\alpha)\gamma  +  \alpha  (2+ 4\eta) \frac{2 (\gamma^2+ \delta^2)}{(1 - 3 \gamma)^2}  + \alpha \eta \gamma \right) \mu \\
     &\leq  \left( (1-\alpha)\gamma  + \left[ \left( 1 - \frac{\delta}{2n}\right)  -  \frac{\sqrt{2}}{\sqrt{n}} \eta \right] \gamma\right) \mu \\
     &\leq \left( (1-\alpha)\gamma  + \left( 1 - \frac{\delta}{2n}\right)  \gamma\right) \mu + \gamma \frac{e^{\top} r}{n}.
 \end{align*}
 Therefore, from \eqref{e26}, it follows:
$$
      \sqrt{2} \left\| T_x^{-1} x(\alpha) \circ T_x s(\alpha) - \mu (\alpha) e \right\| \leq \gamma  (1 - \alpha + \alpha \sigma) \mu + \gamma \frac{e^{\top} r}{n} = \gamma \mu(\alpha) < \mu (\alpha). 
$$
 Now, combining the above with Lemma \ref{lem10}, one can observe that we obviously have $T_x^{-1} x(\alpha) \in \interior{(\Kcal)}$ and $T_x s(\alpha) \in \interior{(\Kcal)}$ for each $\alpha \in [0,1]$. Thus, in view of Proposition \ref{prop1}, this means that for every $\alpha \in [0,1]$, it follows that $(x(\alpha), s(\alpha)) \in \interior{(\Kcal)} \times \interior{(\Kcal)}$. Further, we can note that
\begin{align*}
    Ax &= b, &A\Delta x &= 0, \\
    A^{\top} y + s&= c, &A^{\top} \Delta y + \Delta s &= 0,
\end{align*} 
 and thus we have $Ax(\alpha) = b$ and $A^{\top} y(\alpha) + s(\alpha) = c$. Therefore, we have shown that 
 $$ (x(\alpha), s(\alpha), y(\alpha)) \in \Pcal^0 \times \Dcal^0$$
 for every $\alpha \in [0,1]$. 
 
 From here, we apply Lemma \ref{lem9} choosing $\wtx = T_x^{-1} x(\alpha)$ and $\wts = T_x s(\alpha)$, we can conclude that for any $\alpha \in [0,1]$,
 $$ d(x(\alpha), s(\alpha)) \leq \sqrt{2}\left\| T_x^{-1} x(\alpha) \circ T_x s(\alpha) - \mu (\alpha) e \right\| \leq \gamma \mu (\alpha).$$
 
 Thus, (a) follows as $(\widehat{x}, \widehat{s}, \widehat{y}) = (x(1), s(1), y(1)) \in \Ncal_2 (\gamma).$ The statement (b) follows as a consequence of \eqref{e26}. 
\end{proof}

\begin{corollary}\label{c:runIter}
Let $\gamma \in (0, 1/3)$, $\delta \in (0,1)$ and $\eta \in (0,1)$ be constants satisfying 
\begin{equation}\label{e36}
    (2+ 4\eta) \frac{2 (\gamma^2+ \delta^2)}{(1 - 3 \gamma)^2}  + \eta \gamma  \leq \left[ \left( 1 - \frac{\delta}{2n}\right)  -  \frac{\sqrt{2}}{\sqrt{n}} \eta \right] \gamma.
\end{equation}
Then, each iterate $(x^{(k)} , s^{(k)}, y^{(k)})$ generated by Algorithm \ref{a:QIPM} is an element of the neighborhood $\Ncal_2 (\gamma)$ and satisfies 
\[
(x^{(k)})^\top s^{(k)}
\leq
\left(1-\frac{\delta-\eta\gamma}{\sqrt{2n}}\right)^k
(x^{(0)})^\top s^{(0)}.
\]
Consequently, for fixed constants with
$\delta>\eta\gamma$, Algorithm~\ref{a:QIPM}
terminates in
$\Ocal(\sqrt{n}\log(1/\epsilon))$ iterations.

\end{corollary}

Examples of constants that satisfy the condition in Corollary \ref{c:runIter} are $\gamma = \delta = 1/50$ and $\eta = 1/3$. 

\subsection{The quantum newton linear system}\label{ss:solve}
We now discuss how to efficiently implement and solve the quantum Newton linear system using block encodings. Our work is left in general terms of $G \in \Gcal$, such that it extends for every member of the MZ family of directions for SOCO. 

In order to take full advantage of the block encoding framework for QSLA, we pre-compute the scaling matrix $G$, and its inverse, classically, and store these matrices in QRAM. Then, we utilize a factorization of the Newton system so that we can construct the entire system in time $\tilde{\Ocal}(1).$ In Section \ref{ss:construct}, we showed that one can classically construct the Nesterov-Todd and HKM scaling matrices (and their inverses) in time that is linear in $K$, and is therefore more efficient than forming these matrices directly as block encodings. Namely, directly block encoding $G^{-1}$ from a block encoding of $G$ would introduce a dependence on the condition number $\kappa_G$ of $G$.

The following two results establish the factors for the quantum Newton linear system \eqref{e:NewtonQS}.
\begin{proposition}
  \label{prop:ntbe1}
  Let 
  $$ 
        M_1 =  \begin{bmatrix}
    \widetilde{S} G^{\top} \Bcal_{\Ncal} & 0
\end{bmatrix}.
     $$
 Let $\widetilde{S}$,  $G^{\top}$ and $\Bcal_{\Ncal}$ be stored in QRAM. Then, a $(\|M_1\|_F,
  O(\log n), \xi_{M_1})$-block encoding
  of $M_1$ can be constructed in time $\tilde{\Ocal}(1)$.
\end{proposition}

\begin{proof}
Noting that $\widetilde{S}$ is stored in QRAM, using Proposition \ref{prop:qramblockenc} we can construct a $( \| \widetilde{S} \|_F , \Ocal (\log n), \xi_{\widetilde{S}})$-block encoding of $\widetilde{S}$ in time $\tilde{\Ocal}(1)$. Next, with $G^{\top}$ stored in QRAM, we can again apply Proposition \ref{prop:qramblockenc} and construct a $( \| G \|_F , \Ocal (\log n), \xi_{G})$-block encoding of $G^{\top}$ in time $\tilde{\Ocal} (1)$. 

From here we apply Proposition \ref{prop:product} with 
$$
    \xi_{\widetilde{S}} = \frac{\xi_{1}}{2 \|G^{\top} \|_F}~\text{and}~
    \xi_{G} =\frac{\xi_{1}}{2 \|\widetilde{S} \|_F},
$$
yielding a $( \| \widetilde{S} G^{\top} \|_F, \Ocal(\log n), \xi_{1})$-block encoding of $\widetilde{S}G^{\top}$. 

Given that $\Bcal_{\Ncal}$ is stored in QRAM, we implement a $( \| \Bcal_{\Ncal} \|_F , \Ocal (\log n), \xi_{\Bcal_{\Ncal}})$-block encoding of $\Bcal_{\Ncal}$ in time $\tilde{\Ocal} (1)$. We once more apply Proposition \ref{prop:product}, choosing 
$$
    \xi_{2} = \frac{\xi_{M_1}}{2 \| \Bcal_{\Ncal} \|_F}~\text{and}~
    \xi_{\Bcal_{\Ncal}} =\frac{\xi_{M_1}}{2 \| \widetilde{S} G^{\top} \|_F},
$$
which yields a $(\|M_1\|_F,
  O(\log n), \xi_{M_1})$-block encoding
  of $M_1$ can be constructed in time $\tilde{\Ocal}(1)$, as desired.
\end{proof}

\begin{proposition}
  \label{prop:ntbe2}
  Let 
  $$M_2 =\begin{bmatrix}
    0 &-  \widetilde{X} G^{-1} A 
\end{bmatrix}.$$
    Let $\widetilde{X}$, $G^{-1}$ and $A$ be stored in QRAM. Then, a $$(\|M_2\|_F,
  O(\log n), \xi/(\|M_2\|_F \kappa^2 \log^2
  \frac{\kappa}{\xi}))$$
  block encoding of $M_2$ can be constructed in time $\tilde{\Ocal}(1)$.
\end{proposition}
 
\begin{proof}
First, given that $\widetilde{X}$ is stored in QRAM, using Proposition \ref{prop:qramblockenc} we can construct a $( \|\widetilde{X} \|_F , \Ocal (\log n), \xi_{\widetilde{X}})$-block encoding of $\widetilde{X}$ in time $\tilde{\Ocal}(1)$. Next, with $G^{-1}$ stored in QRAM, we can again apply Proposition \ref{prop:qramblockenc} and construct a $$( \| G^{-1} \|_F , \Ocal (\log n), \xi_{G})$$ block encoding of $G^{-1}$ in time $\tilde{\Ocal} (1)$. 

From here we apply Proposition \ref{prop:product} with 
$$
    \xi_{\widetilde{X}} = \frac{\xi_{1}}{2 \|G^{-1} \|_F}~\text{and}~
    \xi_{G} =\frac{\xi_{1}}{2 \| \widetilde{X} \|_F},
$$
yielding a $( \| \widetilde{X} G^{-1} \|_F, \Ocal(\log n), \xi_{1})$-block encoding of $-XG^{-1}$ in time $\tilde{\Ocal} (1)$.. 

Noting that $A$ is stored in QRAM, we implement a $( \| A \|_F , \Ocal (\log n), \xi_{A})$-block encoding of $A$ in time $\tilde{\Ocal} (1)$. We once more apply Proposition \ref{prop:product}, choosing 
$$
    \xi_{2} = \frac{\xi_{M_2}}{2 \| A \|_F}~\text{and}~
    \xi_{A} =\frac{\xi_{M_2}}{2 \| -XG^{-1} \|_F},
$$
which yields a $(\|M_2\|_F,
  O(\log n), \xi/(\|M_2\|_F \kappa^2 \log^2
  \frac{\kappa}{\xi}))$-block encoding
  of $M_2$ can be constructed in time $\tilde{\Ocal}(1)$, as desired.
\end{proof}

The above construction reflects only one possible way to block encode factors of our Newton system constraint matrix\footnote{One alternative would be to compute the products $\widetilde{S} G^{\top} \Bcal_{\Ncal}$ and $-  \widetilde{X} G^{-1} A$ classically and store them in QRAM, the block encodings of $M_1$ and $M_2$ could be trivially implemented in accordance with Proposition \ref{prop:qramblockenc}.}, but proceeding as we have minimizes the amount of classical computation needed.  

\begin{proposition}\label{prop:NTcompact}
  The quantum Newton linear system matrix \eqref{e:NewtonQS} can be written compactly as:
  \begin{equation}
    \label{eq:ntcompact}
    M_{\text{G}} = 
    \begin{bmatrix}
    \widetilde{S} G^{\top} \Bcal_{\Ncal} &-  \widetilde{X} G^{-1} A 
\end{bmatrix},
  \end{equation}
  Let $-\widetilde{X}, \widetilde{S}, G^{-1},  G^{\top},  A$ and $\Bcal_{\Ncal}$ be stored in QRAM. Then, a $$(\|M_{\text{G}}\|_F, \Ocal(\log n),
  \xi/(\kappa^2 \log^2 \frac{\kappa}{\xi}))$$
  block encoding of \eqref{eq:ntcompact}, can be constructed in time $\tilde{\Ocal}(1)$.
\end{proposition}
\begin{proof}
  Carrying out the calculations shows that \eqref{eq:ntcompact}
  corresponds to the Newton linear system.  
  We construct the two following block encodings:
$$
    M_1 =  \begin{bmatrix}
    \widetilde{S} G^{\top} \Bcal_{\Ncal} & 0
    \end{bmatrix} \quad
    M_2 = 
         \begin{bmatrix}
    0 &-  \widetilde{X} G^{-1} A 
\end{bmatrix},
$$
  using Prop.s~\ref{prop:ntbe1}-\ref{prop:ntbe2}. We choose the
  precision of this step so that we obtain $$(\|M_1\|_F, \Ocal(\log n),
  \xi/(\|M_1\|_F \kappa^2 \log^2 \frac{\kappa}{\xi}))$$ and
  $(\|M_2\|_F, \Ocal(\log n), \xi/(\|M_2\|_F \kappa^2 \log^2
  \frac{\kappa}{\xi}))$-block encodings, respectively, where $\kappa$
  refers to the condition number of \eqref{eq:ntcompact}, here and
  below. We add these two block encodings together using
  Proposition~\ref{prop:lincombblock}, obtaining a $$(\max\{\|M_1\|_F,
  \|M_2\|_F\}, \Ocal(\log n), \xi/(\kappa^2 \log^2
  \frac{\kappa}{\xi}))$$-block encoding of \eqref{eq:ntcompact}, in
  time $\tilde{\Ocal}(1)$. Since $\max\{\|M_1\|_F, \|M_2\|_F\} =
  \Ocal(\|M_{\text{G}}\|_F)$, we obtain the claimed result.
\end{proof}

For completeness, we now use the factorization $M_G = M_1 + M_2$ to solve the Newton system.
\begin{theorem}\label{t:NTt}
  There is a quantum algorithm that given $$\ket{\sigma \mu e - \widetilde{X}\wts }$$ and access to QRAM data structures encoding
 $\widetilde{S}$, $\widetilde{X}$, $G^{-1}$ $G^{\top}$, $\Bcal_{\Ncal}$, outputs a state $\xi$-close to
  $\ket{\Delta z \circ \Delta y }$ in time $\tilde{\Ocal}(\kappa)$, 
  using the an appropriate direction from the MZ family of directions. We can also output an estimate of $\|\Delta
 z \circ \Delta y\|$ with relative error $\delta$ by
  increasing the running time by a factor $\frac{1}{\delta}$.
\end{theorem}
\begin{proof}
  This is a direct consequence of Prop.~\ref{prop:NTcompact} and
  Thm.~\ref{thm:qlsa}.
\end{proof}

\subsection{Complexity} 
The first result of this section bounds the per-iteration cost of the IF-QIPM for SOCO in terms of its key subroutines. 

\begin{proposition}
   Each iteration of the IF-QIPM has a cost of 
   $$T_{iter} = T_{NT} + T_{progress},$$
   where $T_{NT}$ is the quantum gate complexity of obtaining a classical solution to the Newton linear system, and $T_{progress}$ is the number of classical arithmetic operations required to prepare the next iteration. 
\end{proposition}

\begin{corollary}\label{corr:costPerIterIF}
Every iteration of the IF-QIPM detailed in Algorithm \ref{a:QIPM} has a quantum gate complexity of $$\Ocal \left(\left(K \kappa^2 \theta + K^2 \right) \cdot \operatorname{polylog} \left(K, \kappa, \frac{1}{\epsilon} \right) \right)$$ and requires $\Ocal(n^4)$ classical arithmetic operations. 
\end{corollary} 

\begin{proof}
In each iteration, we must prepare and solve the NT Newton linear system \eqref{e:NewtonQS}, and obtain a classical estimate of the quantum state encoding its solution. For this step, we treat Algorithm \ref{a:iterative refinement for LS} as a quantum subroutine that returns a classical description of the solution to the Newton system, and by Theorem \ref{theo: final complexity} this requires time
$$T_{NT} = \Ocal \left(\left( K  \kappa^2 \theta + K^2 \right) \text{polylog} \left(K, \kappa, \frac{1}{\zeta} \right) \right).$$
 
From here, we must compute the primal and dual search directions $\Delta x$ and $\Delta s$ using our classical estimates of $\Delta y$ and $\Delta z$, and update the solution $(x,y,s)$ in order to proceed to the next iteration. Additionally, we also need to compute the scaling matrix $G$ and its inverse. Computing $\Delta X$ and $\Delta S$ amounts to carrying out classical matrix-vector multiplication, which requires $\Ocal(K^2)$ arithmetic operations. Likewise, updating the solution corresponds to standard element-wise addition, and can be accomplished using $\Ocal(K)$ arithmetic operations. Following the discussion of Section \ref{ss:construct}, it follows that given classical access to $x$ and $s$, the scaling matrix $G$ and its inverse can be constructed with $\Ocal (K^2)$ arithmetic operations in the worst case. That is, we have: 
$$T_{progress} = \Ocal(K^2 + K) = \Ocal (K^2),$$
and the proof is complete.  
\end{proof}

The final result of this section bounds the overall running time of the IF-IR-QIPM, and is an immediate consequence of the previous corollary and the iteration bound discussed earlier. 

\begin{theorem}\label{t:runtimeIF}
A quantum implementation of Algorithm \ref{a:QIPM} with access to QRAM outputs an $\epsilon$-optimal solution $(x^*, y^*, s^*)$ to the primal-dual SDO pair \eqref{e:SOCO}-\eqref{e:SOCOD} in time 
$$\Ocal \left(\sqrt{n}\left(K \kappa^2 \alpha + K^2 \right) \cdot \operatorname{polylog} \left(K, \kappa, \frac{1}{\epsilon} \right) \right).$$
\end{theorem}

\begin{proof}
The result is a direct consequence of Corollaries~\ref{c:runIter} and \ref{corr:costPerIterIF}.
\end{proof}

We are now in a position to bound the overall running time of our IF-QIPM detailed in Algorithm \ref{a:QIPM}.

\section{Iterative Refinement for SOCO}
By utilizing a quantum subroutine to solve our quantum Newton linear systems, the IF-QIPM detailed in Algorithm~\ref{a:QIPM} for SOCO achieves a speedup with respect to the number of variables over its classical analogue. However, the use of QLSA leads to a dependence on the universal condition number bound $\kappa$, which is particularly problematic in the framework of IPMs because the condition number of the Newton linear system coefficient matrix can grow as the primal-dual iterates approach optimality \cite{mohammadisiahroudi2025quantum}.

In this section, we investigate whether an iterative refinement (IR) method for SOCO can mitigate the dependence of QIPMs on $\kappa$ and $1/\epsilon$. As in the IR scheme for SDO of \cite{mohammadisiahroudi2025quantum}, the idea is to solve a series of related problems using limited precision in order to construct a high-precision solution. Specifically, we treat the IF-QIPM in Algorithm~\ref{a:QIPM} as a SOCO oracle that returns a feasible $\epsilon$-optimal solution. At a high level, the resulting scheme is similar to the methodology used for solving Newton linear systems in Section~\ref{ss:IR}, except that the refinement is performed at the optimization-problem level.

Consider the set of $\epsilon$-precise solutions to the primal-dual pair \eqref{e:SOCO}--\eqref{e:SOCOD}:
\[
\Pcal\Dcal_{\epsilon}
= \left\{(x,y)\in\Kcal\times\R{m}: Ax=b,\;
 c-A^\top y\in\Kcal,\;
 x^\top(c-A^\top y)\leq\epsilon\right\},
\]
where $s=c-A^\top y$ is the dual slack and $x^\top s$ is the complementarity gap. Thus, an $\epsilon$-precise solution is also an $\epsilon$-optimal primal-dual feasible solution.

Suppose that $(x,s,y)$ is the current primal-dual feasible solution of \eqref{e:SOCO}--\eqref{e:SOCOD}. We use $(x,s,y)$ to shift the problem towards the origin:
\[
\hat b\gets b-Ax=0,\qquad
\hat c\gets c-A^\top y=s,
\]
and scale the shifted problem data as $(A,\bar b,\bar c)=(A,\varphi\hat b,\varphi\hat c)$, where $\varphi\geq1$ is a scaling factor. As in the IR method for SDO \cite{mohammadisiahroudi2025quantum}, the refining problem must also ensure that the updated primal solution remains in $\Kcal$.

The \textit{primal refining problem} is
\begin{equation}
 z_{\bar P}=\min_{\bar x}\left\{
 \bar c^\top\bar x:
 A\bar x=\bar b,\quad
 x+\frac{1}{\varphi}\bar x\in\Kcal
 \right\}.
 \tag{$\bar P$}\label{e:SOCOss}
\end{equation}
Its dual is
\begin{equation}
 z_{\bar D}=\max_{(\bar y,\bar s)}\left\{
 \bar b^\top\bar y-\varphi x^\top\bar s:
 A^\top\bar y+\bar s=\bar c,\quad\bar s\in\Kcal
 \right\}.
 \tag{$\bar D$}\label{e:SOCODss}
\end{equation}
Observe that the dual objective involves the \emph{current} primal iterate $x$, not the primal correction $\bar x$.

The complementarity gap of the refining pair is
\[
 \left(\varphi x+\bar x\right)^\top\bar s.
\]
Consequently, the appropriate set of $\epsilon$-optimal refining solutions is
\[
\overline{\Pcal\Dcal}_{\epsilon}
=\left\{(\bar x,\bar y,\bar s):
 A\bar x=\bar b,\quad
 x+\frac{1}{\varphi}\bar x\in\Kcal,\quad
 A^\top\bar y+\bar s=\bar c,\quad\bar s\in\Kcal,\quad
 (\varphi x+\bar x)^\top\bar s\leq\epsilon
 \right\}.
\]
Given an $\epsilon$-optimal solution $(\bar x,\bar y,\bar s)$ of the refining problem, we update
\[
 x\gets x+\frac{1}{\varphi}\bar x,\qquad
 y\gets y+\frac{1}{\varphi}\bar y,\qquad
 s\gets\frac{1}{\varphi}\bar s.
\]

Although \eqref{e:SOCOss} is written with a shifted cone constraint, it can be solved as an ordinary SOCOP. Indeed, with $z=\varphi x+\bar x$, the refining pair becomes, up to an additive constant in the primal objective,
\begin{align*}
 \min_z\quad &(\varphi s)^\top z
 &\text{subject to}\quad &Az=\varphi b,\quad z\in\Kcal,\\
 \max_{\bar y,\bar s}\quad &(\varphi b)^\top\bar y
 &\text{subject to}\quad &A^\top\bar y+\bar s=\varphi s,\quad\bar s\in\Kcal.
\end{align*}
Its primal-dual gap is $z^\top\bar s$. Thus, a standard SOCO oracle can solve the refining pair to a gap of at most $\epsilon$, and we recover $\bar x=z-\varphi x$.

We now present the IR method for SOCO in Algorithm~\ref{alg:iterative refinement SOCO}. The algorithm takes as input the problem data and two precision parameters: \textit{(i)} $\epsilon$, the fixed precision used for the intermediate SOCOPs, and \textit{(ii)} $\tilde\epsilon$, the desired precision of the final solution. We first obtain an $\epsilon$-optimal feasible solution to the original problem. Each subsequent iteration constructs a refining problem, solves it to the same fixed precision, updates the primal-dual solution and the scaling factor, and terminates once the complementarity gap is at most $\tilde\epsilon$.

\begin{algorithm}[tb]
\textbf{Input}: Problem data $A\in\R{m\times K}$, $b\in\R{m}$, $c\in\R{K}$; tolerances $0<\tilde\epsilon\ll\epsilon<1$; an interior feasible starting point for Algorithm~\ref{a:QIPM}.\\
\textbf{Output}: A feasible $\tilde\epsilon$-optimal solution $(x,s,y)$ to \eqref{e:SOCO}--\eqref{e:SOCOD}.\\
$(x^{(1)},s^{(1)},y^{(1)})\gets\textbf{solve}\ (A,b,c)$ to precision $\epsilon$ using Algorithm~\ref{a:QIPM}.\\
$k\gets1$ and $g_1\gets(x^{(1)})^\top s^{(1)}$.\\
\textbf{If} $g_1=0$, return $(x^{(1)},s^{(1)},y^{(1)})$.\\
$\varphi^{(1)}\gets1/g_1$.\\
\textbf{while} $g_k>\tilde\epsilon$:
\begin{enumerate}
 \item Compute residuals
 \[
 \hat b\gets b-Ax^{(k)}=0,\qquad
 \hat c\gets c-A^\top y^{(k)}=s^{(k)}.
 \]
 \item Scale shifted problem data:
 \[
 (\bar b,\bar c)=(\varphi^{(k)}\hat b,\varphi^{(k)}\hat c)
 =(0,\varphi^{(k)}s^{(k)}).
 \]
 \item $(\bar x^{(k)},\bar y^{(k)},\bar s^{(k)})\gets\textbf{solve}$
 the refining pair \eqref{e:SOCOss}--\eqref{e:SOCODss} to precision $\epsilon$ using Algorithm~\ref{a:QIPM}; equivalently, solve the standard SOCOP with data
 $(A,\varphi^{(k)}b,\varphi^{(k)}s^{(k)})$
 and set $\bar x^{(k)}=z^{(k)}-\varphi^{(k)}x^{(k)}$.
 \item Update the solution:
 \[
 x^{(k+1)}\gets x^{(k)}+\frac{1}{\varphi^{(k)}}\bar x^{(k)},
 \quad y^{(k+1)}\gets y^{(k)}+\frac{1}{\varphi^{(k)}}\bar y^{(k)},
 \quad s^{(k+1)}\gets\frac{1}{\varphi^{(k)}}\bar s^{(k)}.
 \]
 \item Update the gap and scaling factor:
 \[
 g_{k+1}\gets(x^{(k+1)})^\top s^{(k+1)}.
 \]
 If $g_{k+1}=0$, terminate; otherwise set
 \[
 \varphi^{(k+1)}\gets\frac{1}{g_{k+1}}.
 \]
 \item $k\gets k+1$.
\end{enumerate}
\textbf{end}\\
\textbf{Return} $(x^{(k)},s^{(k)},y^{(k)})$.
\caption{Iterative Refinement for SOCO}
\label{alg:iterative refinement SOCO}
\end{algorithm}

The following theorem establishes that the iterates of Algorithm~\ref{alg:iterative refinement SOCO} remain primal-dual feasible and that their optimality gaps converge \emph{quadratically}, extending the argument of \cite[Theorem~2]{mohammadisiahroudi2025quantum} from SDO to SOCO.

\begin{theorem}[Quadratic convergence of IR for SOCO]
\label{thm:quadraticIRSOCO}
Assume that the primal and dual SOCOPs satisfy the interior point condition and that every call to the SOCO oracle returns a primal-dual feasible solution with complementarity gap at most $\epsilon$, where $0<\epsilon<1$. Let $(x^{(k)},s^{(k)},y^{(k)})$ be the current solution, let $(\bar x^{(k)},\bar s^{(k)},\bar y^{(k)})$ be an $\epsilon$-optimal solution to the refining pair at iteration $k$, and define $g_k=(x^{(k)})^\top s^{(k)}>0$. Then the updated solution $(x^{(k+1)},s^{(k+1)},y^{(k+1)})$ is primal-dual feasible and satisfies
\begin{equation}
\label{eq:IRquadraticGap}
 g_{k+1}\leq\epsilon g_k^2.
\end{equation}
In particular, if the first oracle call gives $g_1\leq\epsilon$, then
\begin{equation}
\label{eq:IRdoubleExponent}
 g_k\leq\epsilon^{2^k-1},\qquad k\geq1.
\end{equation}
\end{theorem}

\begin{proof}
Recall that the refining problem data is
\[
(\bar b,\bar c)
=\left(\varphi^{(k)}(b-Ax^{(k)}),
\varphi^{(k)}(c-A^\top y^{(k)})\right)
=(0,\varphi^{(k)}s^{(k)}).
\]
Because the refining oracle returns an $\epsilon$-optimal feasible solution,
\begin{align*}
 A\bar x^{(k)}&=\bar b=0,\\
 x^{(k)}+\frac{1}{\varphi^{(k)}}\bar x^{(k)}&\in\Kcal,\\
 A^\top\bar y^{(k)}+\bar s^{(k)}&=\varphi^{(k)}s^{(k)},\qquad \bar s^{(k)}\in\Kcal,\\
 \left(\varphi^{(k)}x^{(k)}+\bar x^{(k)}\right)^\top\bar s^{(k)}&\leq\epsilon.
\end{align*}
Consequently, $x^{(k+1)}\in\Kcal$. Also, since $\bar s^{(k)}\in\Kcal$ and $\varphi^{(k)}>0$, we have $s^{(k+1)}=\bar s^{(k)}/\varphi^{(k)}\in\Kcal$.

Next, the update preserves primal and dual feasibility. Indeed,
\begin{align*}
 Ax^{(k+1)}
 &=A\left(x^{(k)}+\frac{1}{\varphi^{(k)}}\bar x^{(k)}\right)
 =Ax^{(k)}+\frac{\bar b}{\varphi^{(k)}}=b,\\
 A^\top y^{(k+1)}+s^{(k+1)}
 &=A^\top y^{(k)}+\frac{1}{\varphi^{(k)}}
 \left(A^\top\bar y^{(k)}+\bar s^{(k)}\right)
 =A^\top y^{(k)}+s^{(k)}=c.
\end{align*}

Moreover, the complementarity gap of the updated solution satisfies
\begin{align*}
 g_{k+1}
 &=\left(x^{(k)}+\frac{1}{\varphi^{(k)}}\bar x^{(k)}\right)^\top
 \frac{\bar s^{(k)}}{\varphi^{(k)}}\\
 &=\frac{1}{(\varphi^{(k)})^2}
 \left(\varphi^{(k)}x^{(k)}+\bar x^{(k)}\right)^\top\bar s^{(k)}\\
 &\leq\frac{\epsilon}{(\varphi^{(k)})^2}
 =\epsilon\left(g_k\right)^2,
\end{align*}
where the final equality follows from $\varphi^{(k)}=1/g_k$. This establishes \eqref{eq:IRquadraticGap}.

It remains to show \eqref{eq:IRdoubleExponent}. Since $g_1\leq\epsilon=\epsilon^{2^1-1}$, the claim holds for $k=1$. Suppose that $g_k\leq\epsilon^{2^k-1}$. Then
\[
 g_{k+1}\leq\epsilon g_k^2
 \leq\epsilon\left(\epsilon^{2^k-1}\right)^2
 =\epsilon^{2^{k+1}-1}.
\]
Thus \eqref{eq:IRdoubleExponent} follows by induction. The proof is complete.
\end{proof}

\begin{corollary}[Iteration complexity of IR for SOCO]
\label{cor:IRloglogSOCO}
Algorithm~\ref{alg:iterative refinement SOCO} obtains a $\tilde\epsilon$-optimal feasible solution to \eqref{e:SOCO}--\eqref{e:SOCOD} after at most
\[
\left\lceil
\log_2\!\left(1+\frac{\log(1/\tilde\epsilon)}{\log(1/\epsilon)}\right)
\right\rceil
=\Ocal\!\left(\log\log\frac{1}{\tilde\epsilon}\right)
\]
fixed-precision SOCO oracle calls, including the initial call, for fixed $\epsilon\in(0,1)$ and sufficiently small $\tilde\epsilon$.
\end{corollary}
\begin{proof}
By Theorem~\ref{thm:quadraticIRSOCO}, after the $k$th oracle call the complementarity gap satisfies $g_k\leq\epsilon^{2^k-1}$. It is therefore sufficient to choose $k$ such that $\epsilon^{2^k-1}\leq\tilde\epsilon$. Taking logarithms, this holds whenever
\[
 2^k-1\geq\frac{\log(1/\tilde\epsilon)}{\log(1/\epsilon)},
\]
which gives the stated bound.
\end{proof}

The proposed IR method therefore exhibits quadratic convergence of the complementarity gap, even when strict complementarity fails or the optimal solution is degenerate, provided the feasible oracle and the stated assumptions are satisfied. This property is independent of whether the intermediate SOCOPs are solved classically or quantumly. As noted for SDO in \cite{mohammadisiahroudi2025quantum}, the number of iterations of the \emph{inner} IPM may grow because the initial duality gaps of successive refining problems need not be uniformly bounded; the outer double-logarithmic iteration bound does not by itself imply a double-logarithmic total runtime.

\subsection{The relationship between $\kappa$ and $\epsilon$, and the complexity of the IR-IF-QIPM}

To motivate the idea at hand, let us consider the case of linear optimization. In \cite{mohammadisiahroudi2021inexact} it was shown that for the LO case, when using a nullspace representation of the search directions the condition number bound of the Newton linear system coefficient matrix is given by 
$$ \kappa = \Ocal \left( \kappa_A \frac{1}{\mu} \right),$$
where $\kappa_A$ is the condition number of the constraint matrix $A$. We reiterate here that this is illustrates precisely why dependence on the condition number is problematic for QIPMs; we seek to follow the central path as $\mu \to 0$, which of course implies $\kappa$ will almost always grow to infinity as we reach optimality, regardless of the problem class (linear, second-order conic, semidefinite), or whether the problem data $A$ itself is well-conditioned. 

On the other hand, if we are using our QIPM to solve the LO problem at hand to $\epsilon$-optimality, $\mu > \epsilon$ holds for every iteration of the QIPM, and we have
$$\Ocal \left( \kappa_A \frac{1}{\mu} \right) =  \Ocal \left( \kappa_A \frac{1}{\epsilon} \right).$$
Hence, if we were to solve our LO problem using Algorithm \ref{alg:iterative refinement SOCO}, we could again use a moderate value for our \textit{fixed} precision parameter, and in each call to our QIPM, the condition number of the Newton system coefficient matrix would be bounded as 
$$ \kappa = \Ocal (\kappa_A).$$
Thus, at least in the linear case, using an outer refining loop as outlined in Algorithm \ref{alg:iterative refinement SOCO} would appear to provide a substantial improvement over the na\"ive approach.

\begin{lemma}[Condition number of the NT Newton system]
\label{lem: coniditon}
Let $A\in\mathbb{R}^{m\times K}$ have full row rank,
and let $\Bcal_{\Ncal}\in\mathbb{R}^{K\times(K-m)}$
have orthonormal columns spanning $\Ncal(A)$.
Assume that the primal and dual SOCOPs satisfy
the interior point condition.

Let $(x,y,s)\in\Ncal_2(\gamma)$, where
$\gamma\in(0,1/3)$ and $0<\mu\leq\mu_0$
for some fixed $\mu_0>0$.
Let $G$ be the Nesterov--Todd scaling matrix,
and define the OSS Newton matrix
\[
M_G=
\begin{bmatrix}
\widetilde S G^\top\Bcal_{\Ncal}
&
-\widetilde XG^{-1}A^\top
\end{bmatrix}.
\]
Then,
\[
\kappa_2(M_G)
=
\Ocal\left(
\frac{1}{\mu}
\frac{\max\{1,\|A\|_2\}}
{\min\{1,\sigma_{\min}(A)\}}
\right),
\]
where the hidden constant depends on the fixed
problem data, $\gamma$, and $\mu_0$.

In particular, if $\|A\|_2=1$, then
\[
\boxed{
\kappa_2(M_G)
=\Ocal\left(\frac{\kappa_A}{\mu}\right),
}
\]
where $\kappa_A=\kappa_2(A)$.
\end{lemma}
\begin{proof}
Let $G$ be the Nesterov--Todd scaling matrix.
By its definition, $G$ is symmetric positive definite
and satisfies
$G^\top x=G^{-1}s.$
Denote the common scaled variable by
$v=G^\top x=G^{-1}s.$
Consequently,
\[
\widetilde X=\widetilde S=\mat(v)=W,
\]
and the Newton matrix can be written as
\begin{equation}
\label{eq:MGfactor}
M_G=
W
\begin{bmatrix}
G^\top\Bcal_{\Ncal}&-G^{-1}A^\top
\end{bmatrix}.
\end{equation}
We first establish bounds on $W$ and $G$,
and then analyze $M_G$ directly.

\textit{Step 1: Bounds on the scaled variable.}
Since $(x,y,s)\in\Ncal_2(\gamma)$,
the scale invariance of the centrality measure
implies
\[
d_\infty(v,v)
\leq d_2(v,v)
=d_2(x,s)
\leq\gamma\mu.
\]
Recall that
$w_{vv}=T_vv=v\circ v.$
The Jordan eigenvalues of $v\circ v$ are
the squares of the Jordan eigenvalues of $v$.
Hence, for every $i$ and $j\in\{0,1\}$,
\[
\left|
\bigl(\lambda_i^j(v)\bigr)^2-\mu
\right|
\leq\gamma\mu.
\]
Because $v\in\interior{(\Kcal)}$, its
Jordan eigenvalues are positive. Therefore,
\[
\sqrt{(1-\gamma)\mu}
\leq\lambda_i^j(v)
\leq\sqrt{(1+\gamma)\mu}.
\]
The eigenvalues of $W=\mat(v)$ lie between
the smallest and largest Jordan eigenvalues
of $v$. Consequently,
\begin{equation}
\label{eq:Wspectral}
\sqrt{(1-\gamma)\mu}\,I
\preceq W
\preceq
\sqrt{(1+\gamma)\mu}\,I.
\end{equation}
\begin{equation}
\label{eq:Wbounds}
\|W\|_2
\leq\sqrt{(1+\gamma)\mu},
\qquad
\sigma_{\min}(W)
\geq\sqrt{(1-\gamma)\mu}.
\end{equation}

\textit{Step 2: Uniform bounds on the primal
and dual variables.}
By the interior point condition, there exist
strictly feasible points $x^0$ and $(y^0,s^0)$
such that $Ax^0=b$ and $A^\top y^0+s^0=c$
with $x^0,s^0\in\interior{(\Kcal)}$.
Since the second-order cone is self-dual,
there exist constants $\delta_x,\delta_s>0$
such that
\[
(x^0)^\top z\geq\delta_x\|z\|_2,
\qquad
(s^0)^\top z\geq\delta_s\|z\|_2,
\quad \forall z\in\Kcal.
\]
Let
$g^0=(x^0)^\top s^0
=c^\top x^0-b^\top y^0.$
For any feasible iterate with
$x^\top s=n\mu\leq n\mu_0$,
weak duality yields
\[
(s^0)^\top x
=c^\top x-b^\top y^0
\leq g^0+n\mu_0.
\]
Similarly,
\[
(x^0)^\top s
=c^\top x^0-b^\top y
\leq g^0+n\mu_0.
\]
Therefore,
\[
\|x\|_2
\leq\frac{g^0+n\mu_0}{\delta_s},
\qquad
\|s\|_2
\leq\frac{g^0+n\mu_0}{\delta_x}.
\]
Thus, there exists a constant $C_0>0$,
independent of $\mu$, such that
\begin{equation}
\label{eq:boundedxs}
\|x\|_2\leq C_0,
\qquad
\|s\|_2\leq C_0.
\end{equation}

\textit{Step 3: Bounds on the NT scaling matrix.}
For each cone, the NT scaling matrix $G_i$
is a symmetric positive definite automorphism
of $\Kcal_i$.
By the structure of such automorphisms
(see Proposition~\ref{prop:tscuchiya-F}),
we have
\[
\|G_i\|_2\leq 2(G_ie_i)_0,
\qquad
\|G_i^{-1}\|_2
\leq 2(G_i^{-1}e_i)_0.
\]
By \eqref{eq:Wspectral}, the scaled variable
satisfies
$v_i\succeq_{\Kcal_i}
\sqrt{(1-\gamma)\mu}\,e_i.$
Since $G_i$ and $G_i^{-1}$ preserve
$\Kcal_i$, and
\[
s_i=G_iv_i,
\qquad
x_i=G_i^{-1}v_i,
\]
we obtain
\begin{align*}
s_i & \succeq_{\Kcal_i}
\sqrt{(1-\gamma)\mu}\,G_ie_i,\\
x_i & \succeq_{\Kcal_i}
\sqrt{(1-\gamma)\mu}\,G_i^{-1}e_i.
\end{align*}
Taking the first coordinate of each
cone inequality gives
$$
(G_ie_i)_0
\leq
\frac{s_{i0}}{\sqrt{(1-\gamma)\mu}},
\quad
\text{and}
\quad
(G_i^{-1}e_i)_0
\leq
\frac{x_{i0}}{\sqrt{(1-\gamma)\mu}}.
$$
Therefore,
$$
\|G_i\|_2
\leq
\frac{2s_{i0}}{\sqrt{(1-\gamma)\mu}},
\quad
\text{and}
\quad
\|G_i^{-1}\|_2
\leq
\frac{2x_{i0}}{\sqrt{(1-\gamma)\mu}}.
$$
Using \eqref{eq:boundedxs} and the
block-diagonal structure of $G$,
there exists a constant $C_G>0$,
independent of $\mu$, such that
\begin{equation}
\label{eq:Gbounds}
\|G\|_2\leq\frac{C_G}{\sqrt{\mu}},
\qquad
\|G^{-1}\|_2
\leq\frac{C_G}{\sqrt{\mu}}.
\end{equation}

\textit{Step 4: Direct analysis of $M_G$.}
Define
$D=
\begin{bmatrix}
G^\top\Bcal_{\Ncal}&-G^{-1}A^\top
\end{bmatrix}.$
By \eqref{eq:MGfactor}, $M_G=WD$.
The two column blocks of $D$ are
orthogonal because
\[
(G^\top\Bcal_{\Ncal})^\top
(G^{-1}A^\top)
=
\Bcal_{\Ncal}^\top
GG^{-1}A^\top
=
\Bcal_{\Ncal}^\top A^\top=0.
\]
Consequently,
\[
D^\top D=
\begin{bmatrix}
\Bcal_{\Ncal}^\top G^2\Bcal_{\Ncal}&0\\
0&AG^{-2}A^\top
\end{bmatrix}.
\]
Since $\Bcal_{\Ncal}$ has orthonormal
columns, we have
$\sigma_{\max}(G\Bcal_{\Ncal})
\leq\|G\|_2,$
and
$\sigma_{\min}(G\Bcal_{\Ncal})
\geq\frac{1}{\|G^{-1}\|_2}.$
Similarly,
$\sigma_{\max}(G^{-1}A^\top)
\leq\|G^{-1}\|_2\|A\|_2,$
and
$\sigma_{\min}(G^{-1}A^\top)
\geq\frac{\sigma_{\min}(A)}{\|G\|_2}.$
Using the block-diagonal structure
of $D^\top D$ and \eqref{eq:Gbounds},
we obtain
\begin{align*}
    \sigma_{\max}(D)
& \leq
\frac{C_G}{\sqrt{\mu}}
\max\{1,\|A\|_2\},\\
\sigma_{\min}(D)
& \geq
\frac{\sqrt{\mu}}{C_G}
\min\{1,\sigma_{\min}(A)\}.
\end{align*}
Finally, from $M_G=WD$ and
\eqref{eq:Wbounds},
\begin{align*}
\sigma_{\max}(M_G)
&\leq
\sigma_{\max}(W)\sigma_{\max}(D)
\leq
C_G\sqrt{1+\gamma}
\max\{1,\|A\|_2\},\\
\sigma_{\min}(M_G)
&\geq
\sigma_{\min}(W)\sigma_{\min}(D)
\geq
\frac{\mu\sqrt{1-\gamma}}{C_G}
\min\{1,\sigma_{\min}(A)\}.
\end{align*}
Therefore,
\[
\begin{aligned}
\kappa_2(M_G)
&=
\frac{\sigma_{\max}(M_G)}
{\sigma_{\min}(M_G)}
\leq
\frac{C_G^2}{\mu}
\sqrt{\frac{1+\gamma}{1-\gamma}}
\frac{\max\{1,\|A\|_2\}}
{\min\{1,\sigma_{\min}(A)\}}.
\end{aligned}
\]
Since $C_G$ and $\gamma$ are independent
of $\mu$, it follows that
\[
\kappa_2(M_G)
=
\Ocal\left(
\frac{1}{\mu}
\frac{\max\{1,\|A\|_2\}}
{\min\{1,\sigma_{\min}(A)\}}
\right).
\]
If $\|A\|_2=1$, the final ratio equals
$\kappa_A$, yielding
\[
\boxed{
\kappa_2(M_G)
=\Ocal\left(\frac{\kappa_A}{\mu}\right).
}
\]
This completes the proof.
\end{proof}

\section{Conclusion}\label{s:con}
In this work we propose and analyze a quantum interior point method that is provably convergent for SOCOPs, addressing the shortcomings of previous such algorithms discussed in the open literature. Furthermore, we provide explicit definitions for the Newton linear systems corresponding to the Monteiro-Zhang family of search directions, together with suitable factorizations that lead to explicit constructions for these matrices as block-encodings, so that they can be readily used for quantum linear algebra subroutines. Our results demonstrate that, by making use of QRAM and block-encoding techniques, we are able to construct and solve the Newton linear system efficiently using quantum linear system solvers. We find that our interior point algorithm provides a speed-up in terms of the number of variables $K$, at the cost of quadratic dependence on the condition number of a constant matrix. 

In addition, we propose an iterative refinement scheme to get a precise optimal solution of a SOCOP at much lower cost than the na\"{\i}ve approach; this iterative refinement scheme has not been previously discussed in the existing literature on quantum or classical interior point methods. Although in this paper we only analyze a hybrid quantum-classical setup, the proposed framework might be of interest for classical computation alone, because it relies on low-precision solves with a condition number that does not grow indefinitely; this may make it suitable for certain types of Krylov subspace methods, e.g., GMRES. This investigation is left for future research.

\section{Acknowledgments}

This work was supported in part by the Defense Advanced Research
Projects Agency (DARPA) under Award No.~W911NF2010022,
\emph{The Quantum Computing Revolution and Optimization:
Challenges and Opportunities}.
The research of Tam\'as Terlaky, Luis Zuluaga, and Giacomo
Nannicini was also supported by the U.S. National Science
Foundation (NSF) under Award No.~2430617,
\emph{ENG-QUANT: Hybrid Quantum Algorithms for Structured
Optimization Problems in Process Systems Engineering}.
Mohammadhossein Mohammadisiahroudi was also supported by
the University of Maryland, Baltimore County (UMBC) through
a Summer Research Faculty Fellowship (SURFF) and faculty
startup funding.\\

\appendix
\section{Omitted Proofs}\label{s:Appendix}

We establish Lemma~\ref{lem:arwblockenc} in two parts. We first construct a block encoding of a single arrowhead matrix $X_i$, which contains the main idea, and subsequently extend the construction to the block-diagonal matrix $\mat (x)$ and account for its implementation with QRAM.

\subsection*{Block encoding of a single arrowhead matrix}

Let $x_i = (x_{i0}, x_{i1}) \in \Kcal_i$ with $x_i \neq 0$, let $X_i$ be the associated arrowhead matrix defined in \eqref{e:3}, and let $\lambda_i \equiv x_{i0} + \| x_{i1} \| = \lambda_{\max} (X_i) > 0$. We assume that $k_i$ is a power of 2, so that $X_i$ acts on a \textit{local register} of $\log k_i$ qubits. If $x_{i1} \neq 0$, we let $\ket{\chi_i} \equiv \ket{(0, x_{i1})}$ denote the amplitude encoding of $(0, x_{i1}) \in \R{k_i}$, which is orthogonal to $\ket{0}$, and define
$$ \ket{\psi_i^{\pm}} = \frac{1}{\sqrt{2}} \left( \ket{0} \pm \ket{\chi_i} \right), \qquad \Gamma_i^{\pm} \equiv I - 2 \ket{\psi_i^{\pm}}\bra{\psi_i^{\pm}}.$$
We let $V_i$ be any unitary on the local register satisfying $V_i \ket{0} = \ket{\psi_i^{+}}$. If $x_{i1} = 0$, we set $V_i = I$ and $\Gamma_i^{\pm} = I - 2 \ket{0}\bra{0}$. Finally, we let $Z_0 \equiv I - 2 \ket{0}\bra{0}$ on the local register, we let $\textup{Had}$ denote the Hadamard gate, and we let $Q_i$ be the single-qubit rotation satisfying
$$ Q_i \ket{0} = \sqrt{\frac{x_{i0}}{\lambda_i}} \ket{0} + \sqrt{\frac{\| x_{i1} \|}{\lambda_i}} \ket{1},$$
which is well defined since $x_i \in \Kcal_i$ implies $x_{i0} \geq \| x_{i1} \| \geq 0$.

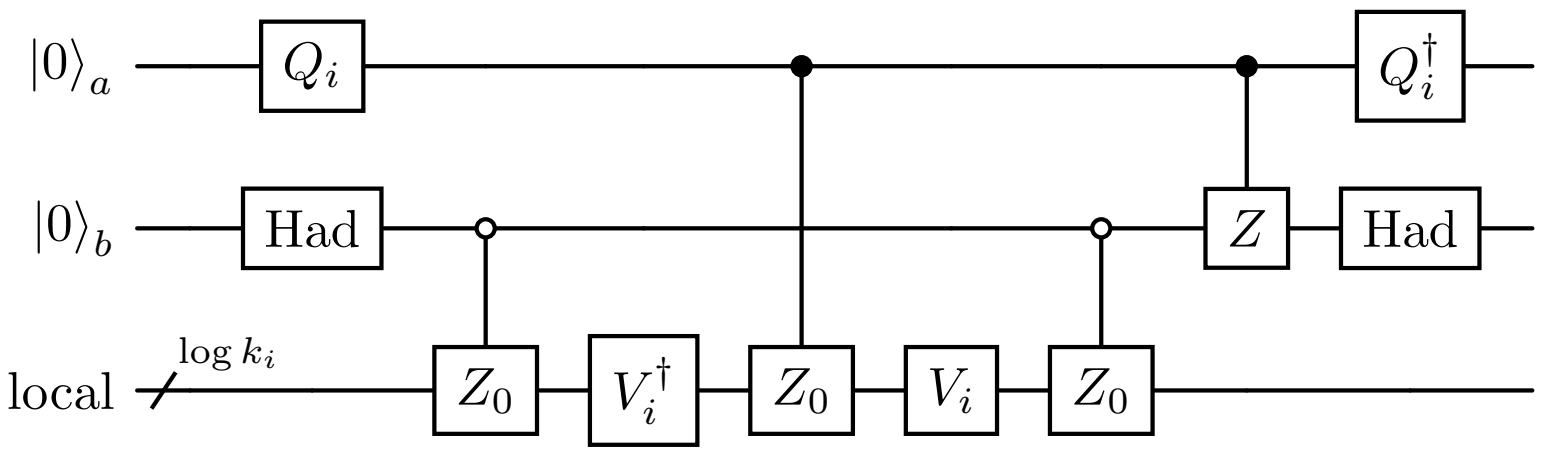
\begin{figure}[tb]
\centering
\begin{quantikz}[row sep=0.45cm, column sep=0.35cm]
\lstick{$\ket{0}_a$} &                     & \gate{Q_i}          &            &                      & \ctrl{2}   &               &            & \ctrl{1} & \gate{Q_i^{\dag}}   & \\
\lstick{$\ket{0}_b$} &                     & \gate{\textup{Had}} & \octrl{1}  &                      &            &               & \octrl{1}  & \gate{Z} & \gate{\textup{Had}} & \\
\lstick{local}       & \qwbundle{\log k_i} &                     & \gate{Z_0} & \gate{V_i^{\dag}}    & \gate{Z_0} & \gate{V_i}    & \gate{Z_0} &          &                     &
\end{quantikz}
\caption{The circuit $U_i$ of Lemma~\ref{lem:arwsingle}, which encodes a single arrowhead matrix $X_i$ with subnormalization factor $\lambda_{\max} (X_i)$. The gates between the two Hadamard gates implement $W_i$ in \eqref{e:arwWi}. An open circle denotes a control on the state $\ket{0}$.}
\label{fig:arwcircuitsingle}
\end{figure}

\begin{lemma}\label{lem:arwsingle}
Let $x_i$, $X_i$, $\lambda_i$, $V_i$ and $Q_i$ be as above, and let $a$ and $b$ be two ancilla qubits. Let $U_i$ be the circuit shown in Figure~\ref{fig:arwcircuitsingle}, that is,
\begin{equation}\label{e:arwUi}
    U_i \equiv \left( Q_i^{\dag} \otimes \textup{Had} \otimes I \right) W_i \left( Q_i \otimes \textup{Had} \otimes I \right),
\end{equation}
where
\begin{equation}\label{e:arwWi}
    W_i \equiv \ket{0}\bra{0}_a \otimes I + \ket{1}\bra{1}_a \otimes \left( \ket{0}\bra{0}_b \otimes \Gamma_i^{-} - \ket{1}\bra{1}_b \otimes \Gamma_i^{+} \right).
\end{equation}
Then
$$ \left( \bra{0}_a \bra{0}_b \otimes I \right) U_i \left( \ket{0}_a \ket{0}_b \otimes I \right) = \frac{1}{\lambda_i} X_i .$$
In particular, if $\lambda_i \geq 1$, then $U_i$ is a $(\lambda_i, 2)$-block encoding of $X_i$. Moreover, $U_i$ can be implemented with a single use of $V_i$ and $V_i^{\dag}$, neither of which is controlled, three controlled applications of $Z_0$, and $\Ocal (1)$ additional one- and two-qubit gates.
\end{lemma}

\begin{proof}
We first write $X_i$ as a linear combination of three unitaries, then show that the gates of Figure~\ref{fig:arwcircuitsingle} implement $W_i$, and finally compute the encoded block.

\textit{Step 1: decomposition of $X_i$.} Suppose that $x_{i1} \neq 0$. From \eqref{e:3} we have
\begin{equation}\label{e:arwsplit}
    X_i = x_{i0} I + \| x_{i1} \| E_i, \qquad E_i \equiv \ket{0}\bra{\chi_i} + \ket{\chi_i}\bra{0}.
\end{equation}
Expanding the definition of $\ket{\psi_i^{\pm}}$, a direct calculation gives
$$ \ket{\psi_i^{+}}\bra{\psi_i^{+}} - \ket{\psi_i^{-}}\bra{\psi_i^{-}} = \frac{1}{2} \left( 2 \ket{0}\bra{\chi_i} + 2 \ket{\chi_i}\bra{0} \right) = E_i .$$
Substituting $\ket{\psi_i^{\pm}}\bra{\psi_i^{\pm}} = \frac{1}{2} ( I - \Gamma_i^{\pm} )$, we obtain
\begin{equation}\label{e:arwlcu}
    E_i = \frac{1}{2} \Gamma_i^{-} - \frac{1}{2} \Gamma_i^{+}, \qquad
    X_i = x_{i0} I + \frac{\| x_{i1} \|}{2} \Gamma_i^{-} - \frac{\| x_{i1} \|}{2} \Gamma_i^{+}.
\end{equation}
The reflections $\Gamma_i^{\pm}$ are unitary, and the absolute values of the three coefficients in \eqref{e:arwlcu} sum to $x_{i0} + \| x_{i1} \| = \lambda_i$. If $x_{i1} = 0$, then $X_i = x_{i0} I$ and the second identity in \eqref{e:arwlcu} holds trivially.

\textit{Step 2: both reflections from one state preparation.} Since $V_i \ket{0} = \ket{\psi_i^{+}}$, we have
$$ V_i Z_0 V_i^{\dag} = I - 2 V_i \ket{0}\bra{0} V_i^{\dag} = \Gamma_i^{+}.$$
Moreover, $Z_0 \ket{\psi_i^{+}} = \frac{1}{\sqrt{2}} \left( - \ket{0} + \ket{\chi_i} \right) = - \ket{\psi_i^{-}}$, and therefore
$$ Z_0 V_i Z_0 V_i^{\dag} Z_0 = Z_0 \Gamma_i^{+} Z_0 = I - 2 \ket{\psi_i^{-}}\bra{\psi_i^{-}} = \Gamma_i^{-}.$$
Both identities also hold when $x_{i1} = 0$. Now consider the gates between the two Hadamard gates in Figure~\ref{fig:arwcircuitsingle}. If $a$ is in the state $\ket{1}_a$, they apply $Z_0 V_i Z_0 V_i^{\dag} Z_0 = \Gamma_i^{-}$ when $b$ is in the state $\ket{0}_b$, and $- V_i Z_0 V_i^{\dag} = - \Gamma_i^{+}$ when $b$ is in the state $\ket{1}_b$. If $a$ is in the state $\ket{0}_a$, the middle reflection is not applied, and the remaining gates reduce to $Z_0 V_i V_i^{\dag} Z_0 = I$ or to $V_i V_i^{\dag} = I$. Comparing with \eqref{e:arwWi}, these gates implement $W_i$, which establishes the claimed gate count.

\textit{Step 3: the encoded block.} Let $\ket{+}_b = \textup{Had} \ket{0}_b$. Since $W_i$ is block diagonal with respect to $a$ and the amplitudes of $Q_i \ket{0}$ are real, from \eqref{e:arwUi} and \eqref{e:arwWi} it follows
\begin{align*}
    \left( \bra{0}_a \bra{0}_b \otimes I \right) U_i \left( \ket{0}_a \ket{0}_b \otimes I \right)
    &= \frac{x_{i0}}{\lambda_i} I + \frac{\| x_{i1} \|}{\lambda_i} \left( \bra{+}_b \otimes I \right) \left( \ket{0}\bra{0}_b \otimes \Gamma_i^{-} - \ket{1}\bra{1}_b \otimes \Gamma_i^{+} \right) \left( \ket{+}_b \otimes I \right) \\
    &= \frac{x_{i0}}{\lambda_i} I + \frac{\| x_{i1} \|}{\lambda_i} \cdot \frac{1}{2} \left( \Gamma_i^{-} - \Gamma_i^{+} \right) = \frac{1}{\lambda_i} X_i ,
\end{align*}
where the final equality follows from \eqref{e:arwlcu}. The proof is complete.
\end{proof}

\subsection*{Proof of Lemma~\ref{lem:arwblockenc}}

We now extend the construction of Lemma~\ref{lem:arwsingle} to $\mat (x) = \diag (X_1, \dots, X_n)$. Only two modifications are required: the state preparation is controlled on the index of the cone, and the weights are rescaled so that every block is encoded with the same subnormalization factor $\alpha$.

\begin{proof}
We first reduce to the case in which all cones have the same dimension. If $n$ is not a power of 2, we append cones with $x_i = 0$, for which $X_i = 0$, until it is. Let $k$ be a power of 2 with $k \geq \max_{i \in [n]} k_i$, let $\bar{x}_i \in \R{k}$ be obtained from $x_i$ by appending $k - k_i$ zeros to $x_{i1}$, and let $E \in \R{nk \times K}$ be the matrix that embeds the coordinates of each $x_i$ into the first $k_i$ coordinates of the $i$-th block of size $k$. The arrowhead matrix of $\bar{x}_i$ is $\diag (X_i, x_{i0} I)$, and hence $\bar{x} = (\bar{x}_1, \dots, \bar{x}_n)$ satisfies
$$ \mat (\bar{x}) E = E \, \mat (x), \qquad E^{\top} \mat (\bar{x}) E = \mat (x), \qquad \lambda_{\max} (\mat (\bar{x})) = \lambda_{\max} (\mat (x)).$$
That is, $\mat (\bar{x})$ leaves the range of $E$ invariant and acts on it as $\mat (x)$, so it suffices to prove the claim for $\bar{x}$. We therefore assume without loss of generality that $k_i = k$ for all $i \in [n]$, and that $n$ and $k$ are powers of 2. Accordingly, $\mat (x)$ acts on a \textit{cone register} of $\log n$ qubits, which holds the index $i$, and the local register of $\log k$ qubits, so that
$$ \mat (x) = \sum_{i \in [n]} \ket{i}\bra{i} \otimes X_i .$$
Recall that $\lambda_i = x_{i0} + \| x_{i1} \|$ and $\alpha = \max \{ 1, \max_{i \in [n]} \lambda_i \}$, so that $\lambda_i \leq \alpha$ for all $i \in [n]$.

\textit{Step 1: the circuit.} Let $V_x \equiv \sum_{i \in [n]} \ket{i}\bra{i} \otimes V_i$, with $V_i$ as in Lemma~\ref{lem:arwsingle} (and $V_i = I$ if $x_i = 0$). By Step 2 of the proof of Lemma~\ref{lem:arwsingle},
\begin{equation}\label{e:arwGamma}
    \Gamma^{+} \equiv V_x \left( I \otimes Z_0 \right) V_x^{\dag} = \sum_{i \in [n]} \ket{i}\bra{i} \otimes \Gamma_i^{+}, \qquad
    \Gamma^{-} \equiv \left( I \otimes Z_0 \right) \Gamma^{+} \left( I \otimes Z_0 \right) = \sum_{i \in [n]} \ket{i}\bra{i} \otimes \Gamma_i^{-}.
\end{equation}
We replace the qubit $a$ by a two-qubit selector register $c$, and the rotation $Q_i$ by unitaries $P_R$ and $P_L$ on the cone register and $c$ that satisfy, for all $i \in [n]$,
\begin{align*}
    P_R \ket{i}\ket{0}_c &= \ket{i} \left( \sqrt{\frac{x_{i0}}{\alpha}} \ket{0}_c + \sqrt{\frac{\| x_{i1} \|}{\alpha}} \ket{1}_c + \sqrt{1 - \frac{\lambda_i}{\alpha}} \ket{2}_c \right), \\
    P_L \ket{i}\ket{0}_c &= \ket{i} \left( \sqrt{\frac{x_{i0}}{\alpha}} \ket{0}_c + \sqrt{\frac{\| x_{i1} \|}{\alpha}} \ket{1}_c + \sqrt{1 - \frac{\lambda_i}{\alpha}} \ket{3}_c \right).
\end{align*}
For each fixed $i$ these form a state-preparation pair in which the amplitudes on $\ket{2}_c$ and $\ket{3}_c$ carry the weight $1 - \lambda_i / \alpha$ that is not used by cone $i$. Define
\begin{equation}\label{e:arwsel}
    W \equiv \ket{0}\bra{0}_c \otimes I + \ket{1}\bra{1}_c \otimes \left( \ket{0}\bra{0}_b \otimes \Gamma^{-} - \ket{1}\bra{1}_b \otimes \Gamma^{+} \right) + \left( \ket{2}\bra{2}_c + \ket{3}\bra{3}_c \right) \otimes I ,
\end{equation}
and
\begin{equation}\label{e:arwU}
    U \equiv \left( P_L^{\dag} \otimes \textup{Had} \right) W \left( P_R \otimes \textup{Had} \right).
\end{equation}
The circuit for $U$ is shown in Figure~\ref{fig:arwcircuit}. Exactly as in Lemma~\ref{lem:arwsingle}, with the controls on $\ket{1}_a$ replaced by controls on $\ket{1}_c$ and using \eqref{e:arwGamma}, the gates between the two Hadamard gates implement $W$, and $V_x$ and $V_x^{\dag}$ are each applied once without being controlled on the ancilla qubits.

\begin{figure}[tb]
\centering
\begin{quantikz}[row sep=0.45cm, column sep=0.3cm]
\lstick{$\ket{0}_c$}    & \qwbundle{2}      & \gate{P_R} &                     &            &                      & \ctrl{3}   &               &            & \ctrl{1} &                     & \gate{P_L^{\dag}} & \\
\lstick{$\ket{0}_b$}    &                   &            & \gate{\textup{Had}} & \octrl{2}  &                      &            &               & \octrl{2}  & \gate{Z} & \gate{\textup{Had}} &                   & \\
\lstick{cone $\ket{i}$} & \qwbundle{\log n} & \ctrl{-2}  &                     &            & \gate[2]{V_x^{\dag}} &            & \gate[2]{V_x} &            &          &                     & \ctrl{-2}         & \\
\lstick{local}          & \qwbundle{\log k} &            &                     & \gate{Z_0} &                      & \gate{Z_0} &               & \gate{Z_0} &          &                     &                   &
\end{quantikz}
\caption{Circuit for the block encoding $U$ of $\mat (x)$ in \eqref{e:arwU}. The gates between the two Hadamard gates implement $W$ in \eqref{e:arwsel}. An open circle denotes a control on $\ket{0}_b$, and a filled circle on the selector register denotes a control on $\ket{1}_c$; the gates $P_R$ and $P_L^{\dag}$ act jointly on the cone and selector registers.}
\label{fig:arwcircuit}
\end{figure}
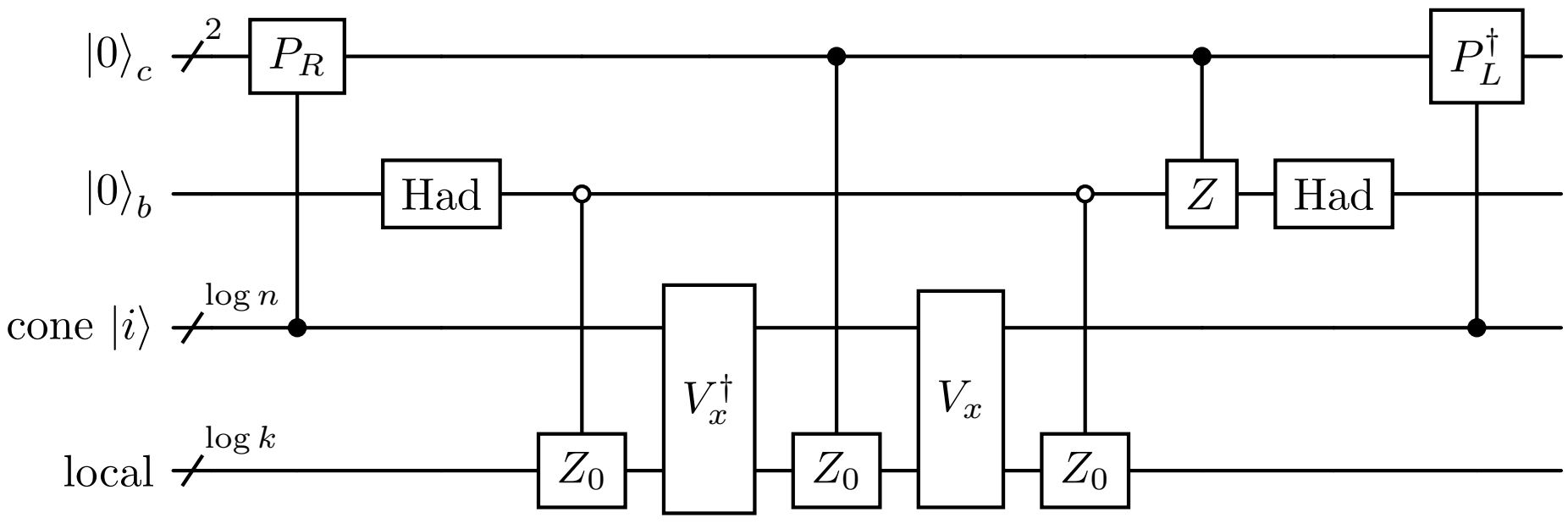

\textit{Step 2: the encoded block.} The unitaries $P_L$, $P_R$ and $W$ are block diagonal with respect to the cone index, so it suffices to consider a fixed $i \in [n]$. If $\lambda_i = 0$, then $X_i = 0$, and the block of $U$ associated with cone $i$ in which $c$ and $b$ start and end in the state $\ket{0}$ vanishes, because $P_R$ and $P_L$ map $\ket{0}_c$ to the orthogonal states $\ket{2}_c$ and $\ket{3}_c$, and $W$ is block diagonal with respect to $c$. Otherwise, let $\ket{q_i}_c \equiv \sqrt{x_{i0} / \lambda_i} \ket{0}_c + \sqrt{\| x_{i1} \| / \lambda_i} \ket{1}_c$, so that
$$ P_R \ket{i}\ket{0}_c = \ket{i} \left( \sqrt{\frac{\lambda_i}{\alpha}} \ket{q_i}_c + \sqrt{1 - \frac{\lambda_i}{\alpha}} \ket{2}_c \right), \qquad
   P_L \ket{i}\ket{0}_c = \ket{i} \left( \sqrt{\frac{\lambda_i}{\alpha}} \ket{q_i}_c + \sqrt{1 - \frac{\lambda_i}{\alpha}} \ket{3}_c \right).$$
Since $W$ is block diagonal with respect to $c$, all terms involving $\ket{2}_c$ or $\ket{3}_c$ vanish. On the span of $\ket{0}_c$ and $\ket{1}_c$, the restriction of $W$ to cone $i$ coincides with $W_i$ in \eqref{e:arwWi}, and $\ket{q_i}$ is the state $Q_i \ket{0}$ of Lemma~\ref{lem:arwsingle}. Hence, the block of $U$ associated with cone $i$ is
$$ \frac{\lambda_i}{\alpha} \left( \bra{q_i} \bra{+}_b \otimes I \right) W_i \left( \ket{q_i} \ket{+}_b \otimes I \right) = \frac{\lambda_i}{\alpha} \cdot \frac{1}{\lambda_i} X_i = \frac{1}{\alpha} X_i ,$$
where the first equality is Lemma~\ref{lem:arwsingle}. Summing over $i$, we obtain
$$ \left( \bra{0}_c \bra{0}_b \otimes I \right) U \left( \ket{0}_c \ket{0}_b \otimes I \right) = \frac{1}{\alpha} \sum_{i \in [n]} \ket{i}\bra{i} \otimes X_i = \frac{1}{\alpha} \mat (x),$$
and hence $U$ is an $(\alpha, 3)$-block encoding of $\mat (x)$.

\textit{Step 3: implementation with QRAM.} It remains to account for the cost and the error of implementing $V_x$, $P_L$ and $P_R$. Let $\ket{r_i}_c$ and $\ket{l_i}_c$ denote the states of the selector register in $P_R \ket{i}\ket{0}_c = \ket{i}\ket{r_i}_c$ and $P_L \ket{i}\ket{0}_c = \ket{i}\ket{l_i}_c$. Consider the matrix in $\R{n \times k}$ whose $i$-th row contains the amplitudes of $\ket{\psi_i^{+}}$ (and of $\ket{0}$ if $x_{i1} = 0$), and the two matrices in $\R{n \times 4}$ whose $i$-th rows contain the amplitudes of $\ket{r_i}_c$ and $\ket{l_i}_c$, respectively. Every row of these matrices is a unit vector. Their nonzero entries, of which there are $\Ocal (K)$ since the padding above only introduces zero entries, can be computed from $x$ and stored in a QRAM data structure using $\tilde{\Ocal} (K)$ classical arithmetic operations. By \cite[Theorem 1]{chakraborty2018power}, for any $\varepsilon > 0$ the map that prepares the state corresponding to the $i$-th row of a stored matrix, controlled on $\ket{i}$, can then be performed with $\varepsilon$-precision in time $\Ocal (\textup{polylog} (K / \varepsilon))$. That is, we can implement unitaries $\widetilde{V}_x = \sum_{i \in [n]} \ket{i}\bra{i} \otimes \widetilde{V}_i$, $\widetilde{P}_R$ and $\widetilde{P}_L$, each of which acts controlled on the cone register, such that the states
$$ \ket{\tilde{\psi}_i} \equiv \widetilde{V}_i \ket{0}, \qquad \ket{i}\ket{\tilde{r}_i}_c \equiv \widetilde{P}_R \ket{i}\ket{0}_c, \qquad \ket{i}\ket{\tilde{l}_i}_c \equiv \widetilde{P}_L \ket{i}\ket{0}_c$$
satisfy $\| \ket{\tilde{\psi}_i} - \ket{\psi_i^{+}} \| \leq \varepsilon$, $\| \ket{\tilde{r}_i} - \ket{r_i} \| \leq \varepsilon$ and $\| \ket{\tilde{l}_i} - \ket{l_i} \| \leq \varepsilon$ for all $i \in [n]$.

Let $\widetilde{U}$ denote the circuit of Figure~\ref{fig:arwcircuit} with $V_x$, $P_R$ and $P_L$ replaced by $\widetilde{V}_x$, $\widetilde{P}_R$ and $\widetilde{P}_L$. Step 2 of the proof of Lemma~\ref{lem:arwsingle} only uses the fact that $V_i$ is unitary, so the gates between the two Hadamard gates of $\widetilde{U}$ implement the unitary $\widetilde{W}$ obtained from \eqref{e:arwsel} upon replacing $\Gamma_i^{+}$ by $\widetilde{\Gamma}_i^{+} \equiv I - 2 \ket{\tilde{\psi}_i}\bra{\tilde{\psi}_i}$ and $\Gamma_i^{-}$ by $\widetilde{\Gamma}_i^{-} \equiv Z_0 \widetilde{\Gamma}_i^{+} Z_0$. For unit vectors $\ket{\phi}$ and $\ket{\phi'}$ we have $\| \ket{\phi}\bra{\phi} - \ket{\phi'}\bra{\phi'} \| \leq \| \ket{\phi} - \ket{\phi'} \|$, and therefore $\| \widetilde{\Gamma}_i^{\pm} - \Gamma_i^{\pm} \| \leq 2 \varepsilon$ for all $i \in [n]$, which yields $\| \widetilde{W} - W \| \leq 2 \varepsilon$. Now fix $i \in [n]$, and let $W^{(i)}$ and $\widetilde{W}^{(i)}$ denote the restrictions of $W$ and $\widetilde{W}$ to cone $i$. As in Step 2, the blocks of $U$ and $\widetilde{U}$ associated with cone $i$ are
$$ \left( \bra{l_i}_c \bra{+}_b \otimes I \right) W^{(i)} \left( \ket{r_i}_c \ket{+}_b \otimes I \right) = \frac{1}{\alpha} X_i \qquad \text{and} \qquad \left( \bra{\tilde{l}_i}_c \bra{+}_b \otimes I \right) \widetilde{W}^{(i)} \left( \ket{\tilde{r}_i}_c \ket{+}_b \otimes I \right),$$
respectively. Since all of the vectors involved have unit norm and $W^{(i)}$, $\widetilde{W}^{(i)}$ are unitary, the triangle inequality implies that these two blocks differ in norm by at most
$$ \| \ket{\tilde{l}_i} - \ket{l_i} \| + \| \widetilde{W} - W \| + \| \ket{\tilde{r}_i} - \ket{r_i} \| \leq \varepsilon + 2 \varepsilon + \varepsilon = 4 \varepsilon .$$
As $\widetilde{U}$ is block diagonal with respect to the cone index, it follows that
$$ \left\| \alpha \left( \bra{0}_c \bra{0}_b \otimes I \right) \widetilde{U} \left( \ket{0}_c \ket{0}_b \otimes I \right) - \mat (x) \right\| \leq 4 \alpha \varepsilon .$$
Choosing $\varepsilon = \frac{\delta}{4 \alpha}$, we conclude that $\widetilde{U}$ is an $(\alpha, 3, \delta)$-block encoding of $\mat (x)$. Its implementation requires $\Ocal (\textup{polylog} (K \alpha / \delta))$ accesses to QRAM and additional gates, and the proof is complete.
\end{proof}

{\hyphenpenalty=100000
\bibliographystyle{plain}
\bibliography{sdpbib_updated}}

\end{document}